\documentclass[11pt,a4paper]{amsart}
\usepackage[a4paper,margin=28mm]{geometry}
\usepackage[T1]{fontenc}
\usepackage{lmodern,amsmath,amssymb,amsthm}
\IfFileExists{microtype.sty}{\usepackage{microtype}}{}
\usepackage{enumitem}
\usepackage{xcolor}
\definecolor{refblue}{HTML}{002FA7}
\definecolor{EquationBrown}{HTML}{6B542E}
\definecolor{citered}{HTML}{800020}
\definecolor{urlblue}{HTML}{304C68}
\usepackage[colorlinks=true,linkcolor=refblue,citecolor=citered,urlcolor=urlblue,
  pdfborder={0 0 0},linktoc=page,bookmarksdepth=1,pdftitle={Log abundance via pluricanonical nonvanishing}]{hyperref}
\setlist[enumerate,1]{label=\textup{(\roman*)},leftmargin=2.1em}
\makeatletter
\renewcommand{\tagform@}[1]{\maketag@@@{\color{EquationBrown}\hypersetup{linkcolor=EquationBrown}%
  (\ignorespaces#1\unskip\@@italiccorr)}}
\makeatother
\newtheorem{theorem}{Theorem}[section]
\newtheorem{proposition}[theorem]{Proposition}
\newtheorem{lemma}[theorem]{Lemma}
\theoremstyle{definition}
\newtheorem{definition}[theorem]{Definition}
\newtheorem{example}[theorem]{Example}
\theoremstyle{plain}
\newcommand{\C}{\mathbb C}
\newcommand{\Q}{\mathbb Q}
\newcommand{\R}{\mathbb R}
\newcommand{\PP}{\mathbb P}
\newcommand{\cO}{\mathcal O}
\newcommand{\cE}{\mathcal E}
\newcommand{\vol}{\operatorname{vol}}
\newcommand{\ord}{\operatorname{ord}}
\newcommand{\rk}{\operatorname{rk}}
\newcommand{\pr}{\operatorname{pr}}
\newcommand{\GMM}{\hyperref[thm:good]{\ensuremath{\mathrm{GMM}}}}
\newcommand{\NV}{\hyperref[q:main]{\ensuremath{\mathrm{NV}}}}
\title{Log abundance via pluricanonical nonvanishing}
\author{Zhengyu Hu}
\address[Zhengyu Hu]{Mathematical Sciences Research Center, Chongqing University of Technology,
Chongqing 400054, China}
\email{zhengyuhu16@gmail.com}
\author{Yunkai Ji}
\address[Yunkai Ji]{Mathematical Sciences Research Center, Chongqing University of Technology,
Chongqing 400054, China}
\email{blsm96197@gmail.com}
\author{Kefeng Liu}
\address[Kefeng Liu]{Mathematical Sciences Research Center, Chongqing University of Technology,
Chongqing 400054, China}
\email{kefengliu@cqut.edu.cn}
\hypersetup{pdfauthor={Zhengyu Hu, Yunkai Ji and Kefeng Liu}}
\date{}
\begin{document}
\raggedbottom
\begin{abstract}
We give a short proof of the good minimal model theorem over $\C$, combining OpenAI's nonvanishing argument with the Cao-P\u{a}un extension theorem for dlt pairs. A log canonical pair $(X,B)$ with an $\R$-boundary, projective over a quasi-projective variety $Z$, has a good minimal model over $Z$ if $K_X+B$ is pseudo-effective over $Z$.

For smooth projective varieties $X$ with $K_X$ pseudo-effective, we deduce pluricanonical nonvanishing from the existence of good minimal models in lower dimensions. If $\kappa(X)=-\infty$, ordinary jets on a projective bundle over $X\times X$ give divisors on $X$ whose multiplicities exceed a volume bound.
\end{abstract}
\maketitle

\tableofcontents

\section{Introduction}

We give a short proof of OpenAI's good minimal model theorem \cite[Theorem~11.1]{Ope26} by comparing linear systems on a projective variety and on a projective bundle over its square. Using the Cao-P\u{a}un extension theorem for dlt pairs \cite[Theorem~1.1]{CP26a}, we prove nonvanishing \cite[Theorem~9.6]{Ope26}, log abundance and the existence of good minimal models without direct use of Frobenius, $L^2$ estimates or closed positive currents.

In OpenAI's proof of jet separation on the projective bundle \cite[Proposition~8.3]{Ope26}, we replace the finiteness argument for covers by a comparison of two ramification divisors (Lemma~\ref{lem:branch}). For a smooth projective variety $X$, Theorem~\ref{thm:ordinary} turns jet separation on the bundle over $X\times X$ into a multiplicity bound at each point of $X$. This bound is sharp on projective space (Example~\ref{ex:sharpness}).

We work over $\C$ unless we say otherwise.

\begin{theorem}[GMM]\label{thm:good}
Let $(X,B)$ be a log canonical \textup{(lc)} pair with $B$ an $\R$-boundary and let $X\to Z$ be a projective morphism to a quasi-projective variety. If $K_X+B$ is pseudo-effective over $Z$, then $(X,B)$ has a good minimal model over $Z$. If $K_X+B$ is nef over $Z$, then it is semiample over $Z$.
\end{theorem}

Smooth pluricanonical nonvanishing is the main step of the induction.

\begin{theorem}[NV]\label{q:main}
Let $X$ be a smooth projective variety with $K_X$ pseudo-effective. Then $H^0(X,\cO_X(mK_X))\ne0$ for some integer $m>0$.
\end{theorem}

\smallskip
\noindent\emph{Sketch of proof.}
For $d\ge0$, $\GMM_d$ and $\NV_d$ denote the respective statements for $\dim X\le d$. Assume $\GMM_{n-1}$. Let $X$ be a smooth projective variety of dimension $n$ with $K_X$ pseudo-effective and $\kappa(X)=-\infty$. A very general member of any covering family of positive-dimensional proper subvarieties of $X$ is of general type (Theorem~\ref{thm:cover}). This leads to a volume bound for the multiplicities of members of $|K_X+tA|_\Q$ for a big effective $\Q$-divisor $A$ and small rational $t>0$ (Proposition~\ref{prop:scalar}).

The projective bundle $Z$ of OpenAI over $X\times X$ \cite[Sections~7--8]{Ope26} compactifies the space of isomorphisms between the fibres of the canonical bundle of $X$ at two points. The identity isomorphisms form a section over the diagonal. We choose a divisor $M$ of large volume on the bundle whose restriction to this section has small volume.

We first fix one point and use boundary extension to exclude multisections of the slice arising from Proposition~\ref{prop:minima-gap}. If jet separation in Proposition~\ref{q:jets} fails, we obtain covering families on a sequence of models. Their general members have uniformly bounded degree and map generically finitely onto both factors. By Lemma~\ref{lem:branch} a branch divisor of the first projection moves. The ramification formula and subadjunction force its degree to tend to zero, contrary to a uniform Seshadri lower bound.

In place of Frobenius in \cite[Section~9]{Ope26}, we use ordinary jets. Let $R$ be the rank of the bundle of $l$-jets of $\cO_Z(kM)$, and let $a$ be the vanishing order of a jet determinant of a single weight along the identity section. If $\tau$ is its coefficient on $X\times X$, the product $\tau(x,-)\tau(-,x)$ defines a divisor $A_x$ on $X$ for general $x$. Exterior products of jets on the slices give a second divisor $T_x$. By Lemmas~\ref{lem:jet-determinant-restrictions} and~\ref{lem:jet-determinant-slices}, we have
$$
 \operatorname{mult}_x(nA_x+2T_x)\ge 2na+2(lR/2-na)=lR.
$$
The terms in $a$ cancel. For $l=(n+2)k$, Theorem~\ref{thm:ordinary} thus gives a divisor of multiplicity at least $1$ at $x$. Adding $(q+1)tA$ as in \eqref{eq:scalar} contradicts Proposition~\ref{prop:scalar} for suitable parameters.

In Section~\ref{sec:good}, after the reduction of Lazi\'c and Meng (Theorem~\ref{thm:reduce-lc}), $\NV_n$ gives an effective representative of the adjoint. In Kodaira dimension zero, boundary extension would give a second member of the adjoint system if any component of the reduced boundary survived the minimal model program (MMP), as in \cite[Section~7]{DHP13}.

\smallskip
\noindent\emph{Remark.}
Cao and P\u{a}un \cite[Theorem~0.1]{CP26b} also deduce $\NV_n$ from $\GMM_{n-1}$, using closed positive currents and covering curves of bounded genus \cite[Theorems~2.6 and~9.1]{CP26b}. Both proofs use determinants of ordinary jets. In the proof of \cite[Theorem~7.3]{CP26b}, Cao and P\u{a}un estimate the rank of the jet map along the diagonal. In Theorem~\ref{thm:ordinary} we use exterior products of slice jets to deduce the sharp multiplicity bound \eqref{eq:highorder} from jet separation in a single degree, without any positivity assumption on the canonical class.

\smallskip
\noindent\textbf{AI disclosure.}
We used AI tools to develop mathematical arguments, draft the manuscript and revise the proofs. The authors take full responsibility for the results and proofs.

\section{Preliminaries}\label{sec:prelim}

\subsection{Notation and the minimal model program}\label{pre:mmp}
We follow \cite{KM98} for the notation and terminology of the minimal model program. As in \cite[Definition~2.2]{LM21}, the map to a good minimal model extracts no divisors and the model need not be $\Q$-factorial. We compute $\kappa(V)$ on a smooth projective model of $V$ and say that $V$ is of general type if $\kappa(V)=\dim V$. We write klt for Kawamata log terminal, dlt for divisorial log terminal and snc for simple normal crossings. A semiample $\R$-divisor is $\R$-linearly equivalent to a positive real combination of semiample Cartier divisors.

\begin{enumerate}[ref=\thesubsection\textup{(\roman*)}]
\item\label{mmp:klt} A projective klt pair $(X,B)$ with $B$ a $\Q$-boundary admits a small $\Q$-factorialisation $X'\to X$ with $X'$ projective. If $K_X+B$ is big, then $(X,B)$ has a good minimal model \cite[Theorem~1.2 and Corollary~1.4.3]{BCHM10}.
\item\label{mmp:scaling} Let $(X,B)$ be a projective $\Q$-factorial dlt pair of dimension $n$ with $B$ a $\Q$-boundary. We can run a $(K_X+B)$-MMP with scaling of an ample divisor. In any infinite sequence of this kind the scaling numbers tend to zero \cite[Corollary~1.2 and Theorem~1.9(ii)]{Bir12}.
\item\label{mmp:special} Under $\GMM_{n-1}$, the flips with ample scaling in~\ref{mmp:scaling} are isomorphisms near $\lfloor B_i\rfloor$ for $i\gg0$, where $B_i$ is the transform of $B$ \cite[Corollary~1.6 and Theorem~2.7]{DHP13}.
\end{enumerate}

\subsection{Adjunction and gluing}\label{pre:glue}
\begin{enumerate}[ref=\thesubsection\textup{(\roman*)}]
\item\label{adj:gluing} Let $(X,B)$ be a projective dlt pair with $B$ a $\Q$-boundary, let $S=\lfloor B\rfloor$ and let $\nu\colon S^\nu\to S$ be its normalisation. If the adjoint divisor $\nu^*((K_X+B)|_S)$ is semiample, then $(K_X+B)|_S$ is semiample by Fujino--Gongyo \cite[Theorem~1.5 and Remark~2.7]{FG14}.
\item\label{adj:subadjunction} Let $u\colon V^\nu\to V$ be the normalisation of an lc centre of a projective pair $(Z,\Theta)$ with $\Theta\ge0$. By subadjunction \cite[Theorem~1.2]{FH23},
$$
 u^*((K_Z+\Theta)|_V)\sim_\R K_{V^\nu}+B_{V^\nu}+M_{V^\nu},
$$
where $B_{V^\nu}\ge0$ and $M_{V^\nu}$ is the pushforward of a nef divisor on a higher model.
\end{enumerate}

\subsection{Extension from the reduced boundary}\label{pre:boundary}
\begin{lemma}\label{lem:boundary}
Assume $\GMM_{n-1}$. Let $(X,S)$ be a projective dlt pair of dimension $n$ with $S$ a reduced $\Q$-Cartier divisor. Suppose $K_X+S$ is nef and $K_X+(1-\delta)S$ is pseudo-effective for some $0<\delta<1$. For all sufficiently divisible $m>0$,
$$
 \operatorname{Bs}|m(K_X+S)|\cap S=\varnothing.
$$
\end{lemma}
\begin{proof}
We can assume $X$ is $\Q$-factorial. By adjunction, $\GMM_{n-1}$ and~\ref{adj:gluing}, the restriction $(K_X+S)|_S$ is semiample. Let $p\colon W\to X$ be a log resolution. For sufficiently divisible $m$, we pull sections of $m(K_X+S)|_S$ back to the coefficient-one part of $p^*(K_X+S)-K_W$, extend them to $W$ by \cite[Theorem~1.1]{CP26a} and descend them to $X$.
\end{proof}

\subsection{Reduction to log smooth pairs}\label{pre:nv}
A projective variety is non-uniruled if and only if its smooth projective models have pseudo-effective canonical divisor \cite[Corollary~0.3]{BDPP13}. The reduction of Lazi\'c and Meng \cite[Theorem~1.3]{LM21} passes to non-uniruled klt pairs with $\Q$-boundaries. There we may replace a pair by a log resolution, giving the exceptional primes rational coefficients just below $1$. The adjoint then differs from the pullback by an effective exceptional divisor \cite[Lemma~2.15]{HH20}.

\begin{theorem}[Lazi\'c--Meng]\label{thm:reduce-lc}
Suppose every projective log smooth pair $(X,B)$ of dimension $n$ such that $K_X$ is pseudo-effective and $B$ is a $\Q$-boundary with $\lfloor B\rfloor=0$ has a good minimal model. Then every projective lc pair of dimension $n$ with an $\R$-boundary and pseudo-effective adjoint has a good minimal model.
\end{theorem}

\begin{theorem}[{\cite[Theorem~2.5]{LP18}}]\label{thm:positive-kappa}
Assume $\GMM_{n-1}$. Let $(X,B)$ be a projective $\Q$-factorial klt pair of dimension $n$ with $B$ a $\Q$-boundary. If $\kappa(X,K_X+B)\ge1$, then $(X,B)$ has a good minimal model.
\end{theorem}

\subsection{Fibrations and Kodaira dimension}\label{pre:fibrations}
\begin{theorem}[Gongyo--Lehmann {\cite{GL13}}]\label{thm:gl-reduction}
Let $X$ be a smooth projective variety of dimension $n$ with $K_X$ pseudo-effective. There is a log resolution $h\colon W\to X$ on which the $K_W$-trivial reduction is a surjective morphism $f\colon W\to Z$ with connected fibres onto a normal projective variety.
\begin{enumerate}[label=\textup{(\arabic*)}]
\item For a general fibre $F$ of $f$, numerical dimension satisfies $\kappa_\sigma(F,K_W|_F)=0$.
\item For a very general $w\in W$,
$$
 K_W\cdot C>0
 \quad\text{for any integral curve }C\ni w\text{ with }\dim f(C)=1.
$$
\end{enumerate}
Assume $\GMM_{n-1}$. If $\dim Z<n$, then $X$ has a good minimal model. To prove that $X$ has a good minimal model, it therefore suffices to consider the case $\dim Z=n$, in which $K_W\cdot C>0$ for every integral curve $C$ through a very general point of $W$.
\end{theorem}
\begin{proof}
Gongyo and Lehmann use a resolution $h\colon W\to X$ on which the $(K_W+\delta E)$-trivial reduction is a morphism, with $E$ the reduced exceptional divisor and $0<\delta<1$. Since $X$ is smooth, $K_{W/X}\ge E$. As $h^*K_X$ is pseudo-effective, we have in the pseudo-effective order
$$
 K_W\preceq K_W+\delta E\preceq(1+\delta)K_W.
$$
On higher models the pullbacks vanish on the same movable curve classes, so the trivial reductions coincide. If $\dim Z<n$ and $\GMM_{n-1}$ holds, then (1) gives a good minimal model of $W$, hence of $X$. If $\dim Z=n$, then $f$ is generically finite, so (2) applies to every integral curve through a very general point of $W$.
\end{proof}

\subsection{Covering families and effective birationality}\label{pre:curves}

Let $(V_t)_{t\in T}$ be a family of subvarieties of a projective variety $X$, with closed incidence variety $U\subset T\times X$. The projection $p\colon U\to T$ is projective with fibres $p^{-1}(t)=\{t\}\times V_t$. The family is covering if the second projection $\mathrm{ev}\colon U\to X$ is dominant.

\begin{theorem}[Hacon--McKernan--Xu {\cite[Theorem~4.0.3]{HMX18}}]\label{thm:effective-bir}
For each positive integer $f$ there is a positive integer $l$ with the following property. Let $(X,B)$ be a projective log smooth pair of dimension $f$ with $B$ reduced. If $K_X+B$ is big, then $|l(K_X+B)|$ defines a birational map.
\end{theorem}

\section{Covering families and the projective bundle}\label{sec:cover}

We study covering families on a projective variety $X$, and describe the projective bundle over $X\times X$ that compares jets at two points. Theorem~\ref{thm:cover} is applied to $X$ in Section~\ref{sec:curves}, and to the projections of covering families from the bundle in Section~\ref{sec:product}.

\subsection{Covering families}
The results of this subsection extend to projective varieties with canonical singularities by passing to a resolution.

\begin{theorem}\label{thm:cover}
Suppose $\GMM_{n-1}$ holds. Let $X$ be a smooth projective variety of dimension $n$ with $K_X$ pseudo-effective. Let $(V_t)$ be a covering family of subvarieties of $X$ with $0<\dim V_t<n$. If a very general member is not of general type, then $X$ has a good minimal model. In particular $H^0(X,\cO_X(mK_X))\ne0$ for some $m>0$.
\end{theorem}
\begin{proof}
Replace $X$ by the log resolution of Theorem~\ref{thm:gl-reduction} and the family by its strict transforms. We may then assume that $K_X\cdot C>0$ for every integral curve $C$ through a very general point of $X$.

Let $I\subset T\times X$ be the incidence variety. For $x\in X$, the fibre of $I\to X$ over $x$ projects isomorphically onto $\{t\in T\mid x\in V_t\}$. We cut $T$ by $\dim I-n$ general hyperplanes. The restricted incidence variety is then dominant and generically finite over $X$. Resolving it and shrinking the cut parameter space, still denoted by $T$, we obtain a smooth projective family $g\colon U\to T$ with evaluation $e\colon U\to X$. For general $t$, the map $e|_{U_t}\colon U_t\to V_t$ is a resolution.

Both $U$ and $X$ are smooth, and $\dim U=n$. For very general $t\in T$, we write $V=V_t$ and $\widetilde V=U_t$. Ramification and adjunction let us choose canonical divisors so that
\begin{equation}\label{eq:ram}
 K_U=e^*K_X+R,\qquad
 K_{\widetilde V}=K_U|_{\widetilde V}=(e|_{\widetilde V})^*K_X+R|_{\widetilde V},\qquad R\geq0.
\end{equation}
Effective approximants to $K_X$ pull back to effective divisors on $\widetilde V$. Hence $(e|_{\widetilde V})^*K_X$ is pseudo-effective, and so is $K_{\widetilde V}$.

By induction, $\widetilde V$ has a good minimal model $V'$, with Iitaka fibration $f\colon V'\to Z$. For sufficiently divisible $m>0$ and some ample divisor $A$ on $Z$ we have $mK_{V'}\sim f^*A$. Since $V$ is not of general type, the general fibres of $f$ have positive dimension. The inverse map $V'\dashrightarrow\widetilde V$ is an isomorphism off a subset of codimension at least two. A general complete intersection curve $C'$ in a general fibre avoids this subset, so its strict transform $C$ satisfies $K_{\widetilde V}\cdot C=K_{V'}\cdot C'=0$. We may take $C$ through a general point $v\in\widetilde V$ with $e(v)$ very general in $X$. By \eqref{eq:ram},
$$
 0=K_{\widetilde V}\cdot C=K_X\cdot e_*C+(R|_{\widetilde V})\cdot C>0,
$$
which rules out the remaining case of Theorem~\ref{thm:gl-reduction}.
\end{proof}

\begin{lemma}\label{lem:pencil}
Assume $\GMM_{n-1}$. Let $X$ be a smooth projective variety of dimension $n$ with $K_X$ pseudo-effective and $\kappa(X)=-\infty$. Let $P$ be an $\R$-Cartier $\R$-divisor on $X$ with $\kappa(X,P)>0$. Then $K_X+cP$ is big for any $c>0$.
\end{lemma}
\begin{proof}
For some $m>0$, the system $|\lfloor mP\rfloor|$ contains a pencil. After resolving the pencil and taking the Stein factorisation, we obtain a fibration $f\colon X\to C$ onto a curve and $mP\sim_\R f^*A+G$, with $A$ ample on $C$ and $G\ge0$, where we still write $P$ for its pullback. Since $\kappa(X)=-\infty$, Theorem~\ref{thm:cover} shows that a very general fibre is of general type. Thus $K_X$ is big over $C$, so $K_X+kf^*A$ is big for $k\gg0$. Adding $kG$ and using convexity with $K_X$, we obtain bigness of $K_X+cP$ for every $c>0$. Bigness descends under birational pushforward.
\end{proof}

\subsection{The projective bundle over two points}\label{pre:bundle}
Let $X$ be a normal projective variety, $S$ a Cartier divisor and $L$ a $\Q$-Cartier $\Q$-divisor. We write $D_i=\pr_i^*D$ for pullback to $X\times X$ by the $i$-th projection. The bundle of one-dimensional quotients in \cite[Section~8]{Ope26} is
$$
 \pi\colon Z=\PP_{X\times X}\bigl(\cO(S_1)\oplus\cO(S_2)\bigr)
       \longrightarrow X\times X,\qquad \xi=[\cO_Z(1)] .
$$
The projections onto the two summands define disjoint sections. Away from them, the maps from both summands to a quotient line $Q$ are isomorphisms
$$
 \cO_X(S)_x\xrightarrow{u} Q\xleftarrow{v}\cO_X(S)_y .
$$
The quotient is determined up to isomorphism by $v^{-1}u$. Over the diagonal $\Delta\subset X\times X$ the summands are the same line, so $\pi^{-1}\Delta=X\times\PP^1$. The section $\Gamma$ given by $[u:v]=[1:1]$ corresponds to the identity.

For a fixed $x\in X$, let $i_x\colon X\to X\times X$ be given by $y\mapsto(x,y)$.
Since $i_x^*\cO(S_1)\simeq\cO_X$ and $i_x^*\cO(S_2)\simeq\cO_X(S)$, base change gives
$$
 T=\pi^{-1}(\{x\}\times X)\simeq\PP_X(\cO_X\oplus\cO_X(S)).
$$

Let $q\ge0$ be an integer and $M=\pi^*(L_1+L_2)+q\xi$. The symmetric powers of the two summands and the K\"unneth formula give, for any positive integer $k$ with $kL$ Cartier,
\begin{equation}\label{eq:bundle-weights}
 H^0(Z,kM)=\bigoplus_{j=0}^{kq}
 H^0(X,kL+jS)\otimes H^0(X,kL+(kq-j)S).
\end{equation}
In local quotient coordinates $[u:v]$ the two sections are $(v=0)$ and $(u=0)$. After trivialising $\cO_X(kL)$ and $\cO_X(S)$ at $x$, restriction to $T$ on the $j$-th summand is
$$
 s_1\otimes s_2\longmapsto s_1(x)s_2u^jv^{kq-j}.
$$
Thus the image in weight $j$ is the coefficient space $H^0(X,kL+(kq-j)S)$ if $x\notin\operatorname{Bs}|kL+jS|$, and zero otherwise.

On the diagonal both summands restrict to $\cO_X(S)$, and therefore $\cO_Z(1)|_{\pi^{-1}\Delta}\simeq\cO_X(S)\boxtimes\cO_{\PP^1}(1)$. Thus
\begin{equation}\label{eq:bundle-diagonal}
 \begin{aligned}
 \cO_Z(kM)|_{\pi^{-1}\Delta}
 &\simeq \cO_X(k(2L+qS))\boxtimes\cO_{\PP^1}(kq),\\
 H^0(\pi^{-1}\Delta,kM|_{\pi^{-1}\Delta})
 &\simeq H^0(X,k(2L+qS))\otimes H^0(\PP^1,\cO_{\PP^1}(kq)).
 \end{aligned}
\end{equation}
On weight $j$, the restriction map is
$$
 s_1\otimes s_2\longmapsto(s_1s_2)\boxtimes u^jv^{kq-j}.
$$
On the identity section $\Gamma$, evaluating at $[1:1]$ adds the products over all weights.

\begin{lemma}\label{lem:multisection}
Let $\pi\colon T=\PP_X(\cO_X\oplus\cO_X(S))\to X$ be the slice above, with tautological class $\xi$. Let $V\subset T$ be an integral multisection of degree $e$ distinct from $T_0=(u=0)$ and $T_\infty=(v=0)$. We restrict divisors to these sections over $X_{\rm reg}$ and take closures on $X$. Then the divisors $D_0=V|_{T_0}$ and $D_\infty=V|_{T_\infty}$ satisfy $D_0-D_\infty\sim eS$.

Suppose $F=\alpha T_0+\beta T_\infty+F'\in|\pi^*L+q\xi|_\Q$, where $F'\ge0$ contains neither section. If $\operatorname{mult}_V F\ge a>0$, then $\alpha+\beta\le q$ and
$$
 aD_0\le F'|_{T_0}\sim_\Q L+(q-\alpha)S,\qquad
 aD_\infty\le F'|_{T_\infty}\sim_\Q L+\beta S.
$$
\end{lemma}

\begin{proof}
Over $X_{\rm reg}$ the class of $V$ differs from $e\xi$ by a pullback. Since $\xi|_{T_0}\sim S$ and $\xi|_{T_\infty}\sim0$, we have $D_0-D_\infty\sim eS$. Also $T_0\sim\xi$ and $T_\infty\sim\xi-\pi^*S$, and hence
$$
 F'\sim_\Q\pi^*(L+\beta S)+(q-\alpha-\beta)\xi.
$$
Since $F'\ge0$, we have $q-\alpha-\beta\ge0$ by restriction to a general fibre. Restricting $F'\ge aV$ to the two sections proves the inequalities.
\end{proof}

\section{Reduction to jet separation}\label{sec:jets}

Assume $\GMM_{n-1}$ and $n\ge2$. To prove $\NV_n$, we construct a divisor of high multiplicity on one factor, using jet separation on the projective bundle. Its multiplicity exceeds the volume bound for vanishing orders.

\subsection{Divisors on the projective bundle}\label{sec:divisors}
Let $X$ be a smooth projective variety of dimension $n$ with $K_X$ pseudo-effective and $\kappa(X)=-\infty$. Let $A$ be an effective big $\Q$-divisor on $X$. For all sufficiently small rational $t>0$ the pair $(X,tA)$ is klt and $K_X+tA$ is big.

Let $\epsilon>0$ be a sufficiently small rational number. For small rational $t>0$ set $\mu_t=\vol(X,K_X+tA)^{1/n}$ and
$$
 r=\lceil\epsilon/\mu_t\rceil,\qquad L=L(t)=r(K_X+tA),\qquad S=K_X .
$$
Since $K_X$ is not big, $\mu_t\to0$ and $\vol(X,L)=(r\mu_t)^n\to\epsilon^n$ as $t\downarrow0$.

On the projective bundle $\pi\colon Z\to X\times X$ of Section~\ref{pre:bundle} we set
\begin{equation}\label{eq:DM}
 M=M(t,q)=\pi^*(L_1+L_2)+q\xi,\qquad q\in\mathbb Z_{>0}.
\end{equation}
By \eqref{eq:bundle-diagonal}, $M|_\Gamma\sim_\Q 2L+qS$. For fixed $q$, $q/r\to0$ as $t\downarrow0$. By \eqref{eq:weights} and \eqref{eq:vol2} we have
$$
 \vol(Z,M)\longrightarrow\frac{(2n+1)!}{(n!)^2}q\epsilon^{2n},\qquad
 \vol(\Gamma,M|_\Gamma)\longrightarrow(2\epsilon)^n .
$$
Hence $\vol(Z,M)$ can be made arbitrarily large by taking $q$ large and then $t$ small, while $\vol(\Gamma,M|_\Gamma)$ stays small. The large volume generates jets at a general point of $Z$ (Section~\ref{sec:product}). Exterior products of jets on the slices, with the two restrictions of the jet determinant coefficient, give a section of an adjoint of $M|_\Gamma$ vanishing to high order at a point (Section~\ref{sec:ordinary}).

\subsection{From jet separation to nonvanishing}

\begin{definition}[Generation of jets]\label{def:jets}
Let $D$ be a Cartier divisor on a projective variety $T$ and let $y\in T$ be a smooth point. For an integer $d\ge0$, we say that $|D|$ generates $d$-jets at $y$ if the restriction map
$$
 H^0(T,\cO_T(D))\longrightarrow \cO_T(D)_y/\mathfrak m_y^{d+1}\cO_T(D)_y
$$
is surjective.
\end{definition}

If $|D|$ generates $d$-jets at $y$, then $|mD|$ generates $md$-jets there for every integer $m\ge1$. Let $\alpha$ be a multi-index with $|\alpha|\le md$. Then $\alpha=\sum_{i=1}^m\alpha_i$ with $|\alpha_i|\le d$. Let $z=(z_1,\ldots,z_{\dim T})$ be local parameters at $y$. After trivialising $\cO_T(D)$ locally, jet generation gives sections $s_i\in H^0(T,D)$ satisfying
$$
 s_i\equiv z^{\alpha_i}\pmod{\mathfrak m_y^{d+1}}.
$$
Since $d+1+|\alpha|-|\alpha_i|\ge|\alpha|+1$, their product satisfies
$$
 \prod_{i=1}^m s_i\equiv z^\alpha\pmod{\mathfrak m_y^{|\alpha|+1}}.
$$
Cancelling terms in order of increasing degree, we can write every jet modulo $\mathfrak m_y^{md+1}$ as a linear combination of these products.

The next three results are proved in Sections~\ref{sec:curves}--\ref{sec:ordinary}. We start with Proposition~\ref{prop:scalar}, whose proof gives the lower bound \eqref{eq:scaling-minima} for Seshadri constants used in Section~\ref{sec:product}.

\begin{proposition}[Jet separation]\label{q:jets}
For each sufficiently small rational $\epsilon>0$ there is an integer $q>0$ such that for all sufficiently small rational $t>0$, the system $|kM|$ generates $(n+2)k$-jets at a general point of $Z$ for all sufficiently divisible $k>0$.
\end{proposition}

\begin{theorem}[Vanishing to high order]\label{thm:ordinary}
Let $W$ be a smooth projective variety of dimension $n\ge2$, $L$ a $\Q$-divisor, $S$ a Cartier divisor and $q$ a positive integer. Let $Z\to W\times W$ and $M$ be as in Section~\ref{pre:bundle}. Suppose $kL$ is Cartier and $|kM|$ generates $l$-jets at a general point of $Z$ for positive integers $k,l$. Then for every $x\in W$ there is a divisor
\begin{equation}\label{eq:highorder}
 D_x\in\left|2L+qS+\frac{l}{(n+2)k}K_W\right|_\Q,\qquad
 \operatorname{mult}_x D_x\ge\frac{l}{(n+2)k}.
\end{equation}
\end{theorem}

\begin{proposition}[Volume bound for vanishing orders]\label{prop:scalar}
There is a constant $C_n\ge1$ depending only on $n$ with the following property. For $X,A$ as in Section~\ref{sec:divisors}, there exists $t_0=t_0(X,A)>0$ such that for every rational $0<t<t_0$ and very general $y\in X$ we have
$$
 \operatorname{mult}_y D\le C_n\mu_t=C_n\,\vol(X,K_X+tA)^{1/n}
$$
for every $D\in|K_X+tA|_\Q$.
\end{proposition}

\begin{proof}[Proof of $\NV_n$ assuming $\GMM_{n-1}$]
Suppose $\kappa(X)=-\infty$. We use the notation of Section~\ref{sec:divisors}, fix a rational number $0<\epsilon\ll1$ and take $q$ as in Proposition~\ref{q:jets}. For small rational $t>0$ and sufficiently divisible $k$, we apply Theorem~\ref{thm:ordinary} with $W=X$ and $l=(n+2)k$.

For a very general $x\in X$, the divisor $D_x$ in \eqref{eq:highorder} has multiplicity at least $1$ at $x$. Since $S=K_X$ and $A\ge0$, we have
\begin{equation}\label{eq:scalar}
 D:=D_x+(q+1)tA\in |(2r+q+1)(K_X+tA)|_\Q .
\end{equation}
By Proposition~\ref{prop:scalar} applied to $D/(2r+q+1)$,
$$
 1\le\operatorname{mult}_x D\le C_n(2r+q+1)\mu_t\longrightarrow 2C_n\epsilon
$$
as $t\downarrow0$. Letting $\epsilon\downarrow0$ gives a contradiction.
\end{proof}

\section{Volume bound for vanishing orders: proof of Proposition~\ref{prop:scalar}}\label{sec:curves}

\subsection{Vanishing orders and base loci}

In this subsection the ground field is uncountable, algebraically closed and of characteristic zero. For Seshadri constants and jet separation we refer to Lazarsfeld \cite[Section~5.1]{Laz04} and for Nakayama constants to Lehmann \cite[Definition~5.1]{Leh13}.

\begin{definition}[Seshadri constant]\label{def:seshadri}
For an ample $\Q$-divisor $P$ on a projective variety $W$ and a smooth point $z\in W$, the Seshadri constant is
$$
 \varepsilon(P;z)=\inf_{C\ni z}\frac{P\cdot C}{\operatorname{mult}_z C},
$$
where $C$ runs over integral curves in $W$ through $z$.

\begin{enumerate}[ref=\thetheorem\textup{(\roman*)}]
\item\label{ses:jets} Let $0<a<\varepsilon(P;z)$. By Serre vanishing on the blowup at $z$, the system $|kP|$ generates $\lfloor ka\rfloor$-jets at $z$ for all sufficiently divisible $k>0$.
\item\label{ses:curve} Let $a>\varepsilon(P;z)$. There is an integral curve $C$ through $z$ with $P\cdot C<a\operatorname{mult}_z C$. By the local intersection inequality, $C$ is contained in any $G\in|kP|$ with $\operatorname{mult}_z G\ge ka$.
\end{enumerate}
\end{definition}

Let $P$ be a big semiample $\Q$-divisor on a normal projective variety $W$ of dimension $d\ge2$, and let $\varphi\colon W\to\bar W$ be the contraction defined by $P$, so that $P\sim_\Q \varphi^*\bar P$ with $\bar P$ ample on $\bar W$. For a very general smooth point $z\in W$, the map $\varphi$ is an isomorphism near $z$. We write $\bar z=\varphi(z)$ and set
$$
 \tau(P)=\sup_{D\in|P|_\Q}\operatorname{mult}_z D,\qquad
 \varepsilon(P)=\varepsilon(\bar P;\bar z).
$$

Let $\beta\colon\operatorname{Bl}_z W\to W$ be the blowup at $z$, with exceptional divisor $E$. For a subvariety $V\subseteq W$ of dimension $j>0$ through $z$, its strict transform is $\operatorname{Bl}_z V\subseteq\operatorname{Bl}_z W$. Since $\beta^*P-\varepsilon(P)E$ is nef, we obtain
\begin{equation}\label{eq:minima-seshadri-degree}
 P^j\cdot V=(\beta^*P-\varepsilon(P)E)^j\cdot\operatorname{Bl}_z V
 +\varepsilon(P)^j\operatorname{mult}_z V
 \ge\varepsilon(P)^j\operatorname{mult}_z V\ge\varepsilon(P)^j.
\end{equation}
Let $0<a<(P^d)^{1/d}$. By asymptotic Riemann--Roch, for sufficiently divisible $k$ we have $\operatorname{length}(\cO_{W,z}/\mathfrak m_z^{\lfloor ka\rfloor+1})=\binom{\lfloor ka\rfloor+d}{d}<h^0(W,kP)$. Hence some $G\in|kP|$ satisfies $\operatorname{mult}_z G\ge\lfloor ka\rfloor+1>ka$, and so $\tau(P)>a$. Taking $V=W$ in \eqref{eq:minima-seshadri-degree}, we obtain
\begin{equation}\label{eq:minima-volume}
 0<\varepsilon(P)\le(P^d)^{1/d}=\vol(W,P)^{1/d}\le\tau(P).
\end{equation}
For positive integers $l,k$ with $kP$ Cartier, let $H_l(k,z)=H^0(W,\cO_W(kP)\otimes\mathfrak m_z^{kl})$, and let $B_z(l)$ be the common zero set of these sections as $k$ varies. Suppose $\varepsilon(P)<l<\tau(P)$, so that $1\le\dim_z B_z(l)\le d-1$. Since $l<\tau(P)$, some $H_l(k,z)$ is nonzero. By Definition~\ref{ses:curve} with $a=l$, there is a curve $\bar C$ through $\bar z$ whose strict transform $C$ satisfies $P\cdot C<l\operatorname{mult}_z C$. Hence $C\subset B_z(l)$.

\begin{lemma}\label{lem:log-adjoint-degree}
Let $(W,B)$ be a projective log smooth pair of dimension $d>0$ with $B$ reduced, and let $N$ be a big nef $\Q$-divisor on $W$. If $K_W+B$ is big, then there is an integer $l_d>0$ depending only on $d$ such that
\begin{equation}\label{eq:minima-log-adjoint}
 (K_W+B)\cdot N^{d-1}\ge l_d^{-1}(N^d)^{(d-1)/d}.
\end{equation}
\end{lemma}

\begin{proof}
By Theorem~\ref{thm:effective-bir}, $|l_d(K_W+B)|$ is birational for some $l_d$ depending only on $d$. On a resolution of this system let $Q$ be its free divisor and use $N$ for the pullback. Then $Q^d\ge1$. By the Khovanskii--Teissier inequality,
$$
 l_d(K_W+B)\cdot N^{d-1}\ge Q\cdot N^{d-1}
 \ge (Q^d)^{1/d}(N^d)^{(d-1)/d}.
$$
\end{proof}

\begin{lemma}[Vanishing along moving base components]\label{lem:minima-vanishing}
Let $P$ be a big semiample $\Q$-divisor on a normal projective variety $W$ of dimension $d$ and let $l$ be a positive integer. Suppose that $0<s=\dim_z B_z(l)<d$ at a very general point $z\in W$. Let $V$ be an $s$-dimensional irreducible component of $B_z(l)$ through $z$. Then the following hold.
\begin{enumerate}
\item $(V,z)$ is a very general member of a covering family $(V_t,\rho(t))_{t\in T}$, where $\rho\colon T\to W$ is dominant and generically finite and $V_t$ is a component of $B_{\rho(t)}(l)$ through $\rho(t)$ for very general $t$.
\item For every $D\in |P|_\Q$ we have
$$
 \operatorname{mult}_V D\ge \operatorname{mult}_z D-l.
$$
\end{enumerate}
\end{lemma}

\begin{proof}
Let $K$ be the function field of $W$ and let $\eta\in W(\overline K)$ be the geometric generic point. By Noetherianity, finitely many sections cut out $B_\eta(l)$ in $W_{\overline K}$, and after taking powers we can use a single degree $k_0$. Hence for every $k$ with $kP$ Cartier,
$$
 \operatorname{Bs}H_l(k_0,\eta)=B_\eta(l)\subseteq\operatorname{Bs}H_l(k,\eta).
$$
For fixed $k$, the linear conditions defining $H_l(k,z)$ have constant rank on a dense open subset of $W$, so the base loci form a closed family there. By constructibility the inclusion holds on a dense open, and by countability it holds for all $k$ at a very general $z$. If $k_0\mid k$, taking powers gives the reverse inclusion, and therefore $\operatorname{Bs}H_l(k,z)=B_z(l)$.

By constancy on a dense open subset, the base locus in degree $k_0$ has local dimension $s$ at $\eta$. The coefficients of finitely many equations defining the irreducible components of $B_\eta(l)$ over $\overline K$ generate a finite extension $K'/K$. Let $\rho\colon T\to W$ be the normalisation of $W$ in $K'$, and take the closures of the components in $T\times W$. After shrinking $T$, each closure has geometrically integral fibres of constant dimension. By constructibility these fibres exhaust $\operatorname{Bs}H_l(k_0,\rho(t))$, none contained in another. Each closure contains the graph of $\rho$ or is disjoint from it according as the component contains $\eta$ or not. Since $\rho$ is dominant and generically finite, a point $t$ over a very general $z$ is very general in $T$. This proves \textup{(i)}.

For \textup{(ii)} we vary $z$ as in \cite[Proposition~2.3]{EKL95}. On the incidence variety $I$ of the family in \textup{(i)}, let $e(t,y)=y$ and $\beta(t,y)=\rho(t)=z$. For fixed $k$, at a general point $o=(t,y)$ of $I$ the map $e$ is smooth and evaluation at $y$ vanishes on $H_l(k,z)$. Since the $(kl-1)$-jet map at $z$ has locally constant rank, evaluation at $y$ is locally a linear combination of the jet rows with regular coefficients. In local frames and \'etale coordinates, for every $f\in H^0(W,kP)$ we have
$$
 e^*f=\sum_{|\alpha|<kl} h_\alpha\,\beta^*(\partial^\alpha f),\qquad h_\alpha\in\cO_{I,o}.
$$
Thus $\ord_y f=\ord_o(e^*f)\ge\ord_z f-kl+1$ for $f\ne0$. The open set for fixed $k$ is independent of $f$. By countability, for very general $t$ the estimate holds for each $k$ at a general $y\in V_t$. For $D\in|P|_\Q$ we take $kD=\operatorname{div}(f)$ in $|kP|$. At a general $y\in V_t$ we have $\ord_y f=k\operatorname{mult}_{V_t}D$. Dividing by $k$ proves \textup{(ii)}.
\end{proof}

\begin{lemma}[Degree of a base component]\label{lem:minima-degree}
In the setting of Lemma~\ref{lem:minima-vanishing}, suppose also that $\dim_z B_z(2l)=s$. Then
$$
 0<P^s\cdot V\le 2^d l^s.
$$
\end{lemma}

\begin{proof}
Since $B_z(l)\subseteq B_z(2l)$ and both have local dimension $s$ at $z$, the subvariety $V$ is a component of both. We take $k$ sufficiently divisible so that $|kP|$ is free and $\operatorname{Bs}H_{2l}(k,z)=B_z(2l)$. As $\varphi$ is an isomorphism near $z$, general members $G_1,\ldots,G_s$ of $|kP|$ cut $V$ transversely in $k^sP^s\cdot V>0$ points $y$, at which $W$ and $V$ are smooth and through which no other component of $B_z(2l)$ passes.

Let $\pi\colon Y\to W$ be the blowup of the zero-dimensional subscheme supported at these points, with ideal $\mathcal I$. We take
$$
 \mathcal I_y=(G_1,\ldots,G_s)+\mathfrak m_y^{kl},\qquad
 \mathcal I\cO_Y=\cO_Y(-E),\qquad Q=\pi^*(kP)-E.
$$
By Lemma~\ref{lem:minima-vanishing}(ii), sections of $H_{2l}(pk,z)$ vanish to order at least $pkl$ along $V$, hence at each $y$. Since $\mathfrak m_y^{pkl}\subseteq\mathcal I_y^p$, these sections lift to $pQ$ for all $p\ge1$.

The divisor $Q$ is nef. Indeed, each $y$ is an isolated common zero of the $G_j$ and of the sections of $H_{2l}(k,z)$. If $C\subset Y$ maps onto a curve through $y$, one of these sections lifts to a section of $Q$ that does not vanish identically on $C$, hence $Q\cdot C\ge0$. On curves contracted by $\pi$ we use the relative ampleness of $-E$ and on curves disjoint from $E$ the nefness of $P$.

Counting conditions at $z$ gives
$$
 h^0(Y,pQ)\ge\dim H_{2l}(pk,z)\ge h^0(W,pkP)-\binom{2pkl+d-1}{d}.
$$
By asymptotic Riemann--Roch and the intersection formula for the blowup,
$$
 (kP)^d-(2kl)^d\le Q^d=(kP)^d-\sum_y e(\mathcal I_y),
$$
where $e(\mathcal I_y)$ denotes Hilbert--Samuel multiplicity. Complete the $G_j$ to regular parameters by $w_1,\ldots,w_{d-s}$. Counting the monomials $G^\alpha w^\beta$ with $kl|\alpha|+|\beta|<pkl$ modulo $\mathcal I_y^p$ gives $e(\mathcal I_y)=(kl)^{d-s}$, and therefore $k^s(P^s\cdot V)(kl)^{d-s}\le(2kl)^d$.
\end{proof}

The next proposition follows the argument with moving base components in \cite[Lemmas~7.2 and~7.3]{Ope26}. For the estimate by subadjunction, see also \cite[Proposition~4.3]{CP26b}.

\begin{proposition}\label{prop:minima-gap}
Let $W_i$, $i\ge1$, be normal projective varieties of dimension $d\ge2$. On each $W_i$ let $\Delta_i$ be an effective $\Q$-divisor and $P_i$ a big semiample $\Q$-divisor. Suppose
$$
 K_{W_i}+\Delta_i\sim_\Q\lambda_i P_i,\quad 0\le\lambda_i\to0,\qquad
 \tau(P_i)\to\infty,\quad \sup_i\varepsilon(P_i)<\infty.
$$
Then, after passing to a subsequence, each $W_i$ admits a covering family whose very general member $V_i$ satisfies the following.
\begin{enumerate}
\item For some $s$ and $C$ independent of $i$, we have
\begin{equation}\label{eq:minima-gap-degree}
 0<s=\dim V_i<d,\qquad 0<P_i^s\cdot V_i\le C.
\end{equation}
\item There are positive numbers $a_i\to\infty$ independent of the choice of $V_i$. For each very general $V_i$ there are divisors $D_{i1},\ldots,D_{ir_i}\in|P_i|_\Q$ such that $V_i$ is an irreducible component of $\bigcap_{j=1}^{r_i}\operatorname{Supp}D_{ij}$ and
$$
 \operatorname{mult}_{V_i}D_{ij}\ge a_i\qquad (1\le j\le r_i).
$$
\item $V_i$ is not of general type. On a resolution $\widetilde V_i\to V_i$, writing $P_i$ also for its pullback, we have
\begin{equation}\label{eq:minima-gap-adjoint}
 \limsup_{i\to\infty} K_{\widetilde V_i}P_i^{s-1}\le0.
\end{equation}
\end{enumerate}
\end{proposition}

\begin{proof}
We fix an integer $l_0>\sup_i\varepsilon(P_i)$ and write $d_i(l)=\dim_{z_i}B_{z_i}(l)$ for a very general $z_i\in W_i$. For each fixed integer $l\ge l_0$ we have $1\le d_i(l)\le d-1$ for $i\gg0$. Let $s$ be the largest value attained infinitely often for some fixed $l\ge l_0$. We pass to the indices with $d_i(l)=s$. For any fixed $b>2l$, the inclusions of base loci give $s\le d_i(2l)\le d_i(b)$, with equality for $i\gg0$ by maximality of $s$. For $b=2l+1,2l+2,\ldots$ we choose successively larger such indices with $\tau(P_i)>b$. Relabelling, we have
$$
 2l<b_i<\tau(P_i),\qquad b_i\to\infty,\qquad d_i(l)=d_i(2l)=d_i(b_i)=s.
$$
We now omit the index $i$. Let $(V,z)$ be a very general member of a family of $s$-dimensional components of $B_z(l)$ through $z$, as in Lemma~\ref{lem:minima-vanishing}(i). Since $B_z(l)\subseteq B_z(2l)\subseteq B_z(b)$, the subvariety $V$ is a component of all three loci. Lemma~\ref{lem:minima-degree} then proves \eqref{eq:minima-gap-degree} with $C=2^dl^s$.

We take $k=k(i)$ sufficiently divisible so that $\operatorname{Bs}H_b(k,z)=B_z(b)$. By Lemma~\ref{lem:minima-vanishing}(ii), the divisors of a basis of $H_b(k,z)$ vanish along $V$ to order at least $k(b-l)$. Dividing them by $k$ proves \textup{(ii)} with $a=b-l$.

Let $c=d-s$ and $R=\cO_{W,\eta_V}$. Since the family covers $W$, we have $\eta_V\in W_{\rm reg}\setminus\operatorname{Supp}\Delta$. The base ideal of $H_b(k,z)$ in $R$ is $\mathfrak m_R$-primary of order at least $ka$. Blowing up $V$ near $\eta_V$, or using the valuation of $V$ if $c=1$, we see that its log canonical threshold $\gamma$ is at most $c/(ka)$. A divisor computing $\gamma$ has centre $V$.

For $h\gg0$ let $\Theta=(\gamma/h)\sum_{i=1}^h G_i$, where the $G_i$ are general members of this system. Then $K_W+\Delta+\Theta\sim_\Q(\lambda+k\gamma)P$. On a log resolution the moving parts are free, with coefficients $\gamma/h<1$. Hence $(W,\Delta+\Theta)$ is lc at $\eta_V$, with lc centre $V$.

For the intersection estimates we may descend the data for each $i$ to a finitely generated field over $\Q$ and embed it in $\C$. Let $u\colon V^\nu\to V$ be the normalisation, $N=u^*(P|_V)$ and $h\colon\widetilde V\to V^\nu$ a resolution. In the subadjunction formula of~\ref{adj:subadjunction} the boundary and moduli divisors have nonnegative intersection with $N^{s-1}$. By the projection formula,
$$
 K_{\widetilde V}(h^*N)^{s-1}=K_{V^\nu}N^{s-1}
 \le (\lambda+k\gamma)P^s\cdot V
 \le C(\lambda+c/a)\longrightarrow0.
$$
This proves \eqref{eq:minima-gap-adjoint}. If $K_{\widetilde V}$ is big for infinitely many $i$, then \eqref{eq:minima-log-adjoint} gives along this subsequence $l_s^{-1}\le(\lambda+c/a)(P^s\cdot V)^{1/s}\to0$, a contradiction.
\end{proof}

\subsection{Good minimal models of the perturbed pairs}\label{sec:scalar}

We return to $\C$. In this subsection and Section~\ref{sec:product} we assume $\GMM_{n-1}$ and take $X,A$ as in Section~\ref{sec:divisors}. For the volume bound see \cite[Proposition~8.1]{Ope26} and, for ample $A$, \cite[Theorem~6.1]{CP26b}.

\begin{proof}[Proof of Proposition~\ref{prop:scalar}]
For each sufficiently small rational $t>0$, let $(X_t,tA_t)$ be a $\Q$-factorial good minimal model of $(X,tA)$, which exists by~\ref{mmp:klt}. The map $\phi_t\colon X\dashrightarrow X_t$ extracts no divisors, and $A_t=(\phi_t)_*A$. Let $D_t=K_{X_t}+tA_t$. On a common resolution $a\colon W\to X$, $b\colon W\to X_t$ we have
\begin{equation}\label{eq:good-model}
 a^*(K_X+tA)=b^*D_t+E_t,\qquad E_t\ge0,\qquad b_*E_t=0 .
\end{equation}
Thus $|ka^*(K_X+tA)|=|kb^*D_t|+kE_t$ for sufficiently divisible $k$. In particular $D_t^n=\mu_t^n$, and corresponding divisors have the same multiplicity at a very general point.

Let $v=\lceil1/\varepsilon(D_t)\rceil$ and $P=vD_t$. By \eqref{eq:minima-volume}, $0<\varepsilon(D_t)\le\mu_t\to0$, so $v\to\infty$ and $1\le\varepsilon(P)\le2$ for small $t$.

We claim that $\tau(P)\le C_n$ for all sufficiently small $t$, with $C_n$ depending only on $n$. Otherwise, for each $i$ there are $X_i,A_i$ as in Section~\ref{sec:divisors} with $\tau(P)>i$ for arbitrarily small rational $t>0$. Since $\mu_t\to0$ for fixed $X_i,A_i$, we can take $t_i$ with $\mu_{t_i}<1/i$. On the corresponding good minimal models $(W_i,t_iA'_i)$ we then have
$$
 K_{W_i}+t_iA'_i=v_i^{-1}P_i,\qquad v_i\to\infty,\qquad 1\le\varepsilon(P_i)\le2,\qquad \tau(P_i)>i.
$$
By Proposition~\ref{prop:minima-gap}, after passing to a subsequence each $W_i$ admits a covering family whose very general member is not of general type. The strict transforms on $X_i$ contradict Theorem~\ref{thm:cover}. Hence, by \eqref{eq:minima-volume} and homogeneity,
\begin{equation}\label{eq:scaling-minima}
 \mu_t\le\tau(D_t)=v^{-1}\tau(P)\le C_n/v\le C_n\varepsilon(D_t)\le C_n\mu_t .
\end{equation}
For $D\in|K_X+tA|_\Q$ we have $(\phi_t)_*D\in|D_t|_\Q$, and so $\operatorname{mult}_y D\le\tau(D_t)\le C_n\mu_t$. Thus $\varepsilon(D_t)\ge c_0\mu_t$ for $c_0=C_n^{-1}$.
\end{proof}

\section{Jet separation on the projective bundle: proof of Proposition~\ref{q:jets}}\label{sec:product}

Following OpenAI \cite[Proposition~8.3]{Ope26}, we fix a very general $x\in X$. We first study the restriction $M_T=M|_T$ of the divisor in \eqref{eq:DM} to the slice $T=\pi^{-1}(\{x\}\times X)$.

\subsection{The moving parts}

Let $\phi_t\colon X\dashrightarrow X_t$ be as in Section~\ref{sec:scalar}, and write $D=K_X+tA$ and $D_t=(\phi_t)_*D=K_{X_t}+tA_t$. For $r>q$ we set
$$
 B=qD,\qquad L_\pm=(r\pm q)D,\qquad N_0=rD_t,\qquad N_\pm=(r\pm q)D_t .
$$
Since $qS$ is pseudo-effective and $B-qS=qtA\ge0$, monotonicity of volume and \eqref{eq:good-model} give
\begin{equation}\label{eq:weights}
 2^nN_0^n\le\vol(X,2L+qS)\le(2+q/r)^nN_0^n .
\end{equation}
We fix $\epsilon>0$ and work along sequences with $q\to\infty$, $t\downarrow0$ and $q/r\to0$. Since $N_0^n=(r\mu_t)^n$, \eqref{eq:scaling-minima} gives
\begin{equation}\label{eq:weight-minima}
 N_\pm^n\longrightarrow\epsilon^n,\qquad
 \varepsilon(N_0)\ge c_0r\mu_t\ge c_0\epsilon,\qquad
 \varepsilon(N_-)\ge (1-q/r)c_0\epsilon .
\end{equation}
The same limits for $N_\pm^n$ hold for fixed $q$ as $t\downarrow0$. Also $K_{X_t}N_0^{n-1}\le r^{-1}N_0^n$ because $A_t\ge0$.

The bundles $Z$ and $T$ have base $\Sigma=X\times X$ and $\Sigma=X$, respectively. We write $\pi$ for the bundle map, $\xi$ for its tautological class and $K_\Sigma,A_\Sigma$ for the sums from the variable factors. Then we have
$$
 M_\Sigma=r\pi^*(K_\Sigma+tA_\Sigma)+q\xi .
$$

\begin{lemma}\label{lem:bundle}
For $r>q$ the volumes satisfy
\begin{align}
 \frac{(2n+1)!}{(n!)^2}q(N_-^n)^2
 &\le\vol(Z,M)\le\frac{(2n+1)!}{(n!)^2}q(N_+^n)^2,\label{eq:vol2}\\
 (n+1)qN_-^n&\le\vol(T,M_T)\le(n+1)qN_+^n.\label{eq:vol1}
\end{align}
For $t$ and $q/r$ sufficiently small, each bundle has a projective $\Q$-factorial klt model $(Z',\Delta)$ with $\Delta\ge0$. On this model, the moving part $P$ of $M_\Sigma$ is big and semiample, and
$$
 K_{Z'}+\Delta\sim_\Q\lambda P,\qquad 0<\lambda\longrightarrow0\quad\text{as }t,q/r\longrightarrow0.
$$
For the slice $T$, after pullback to a common resolution, $P-N_0$ is $\Q$-linearly equivalent to an effective divisor.
\end{lemma}

\begin{proof}
\emph{Step 1. Volume bounds.}
We first find nonzero sections $s_j\in H^0(X,kB+jS)$ for all $|j|\le kq$ and all sufficiently divisible $k$. Since $B-qS=qtA$ and $B+qS=q(2K_X+tA)$ are big, there are a very ample Cartier divisor $A_0$ and an integer $h>0$ such that $C_\pm=h(B\pm qS)-A_0$ are Cartier and have sections. For $k=dh$ we write $j+kq=2ihq+l$ with $0\le l<2hq$. Then
$$
 kB+jS=(d-i)C_-+iC_++dA_0+lS,\qquad 0\le i\le d .
$$
Since $l$ is bounded, $dA_0+lS$ has sections for $d\gg0$.

For $0\le j\le kq$, multiplication by $s_j$ and $s_{-j}$ gives the inclusions
$$
 H^0(X,kL_-)\ \hookrightarrow\ H^0(X,kL+jS)\ \hookrightarrow\ H^0(X,kL_+) .
$$
By \eqref{eq:good-model} the outer spaces are $H^0(X_t,kN_-)$ and $H^0(X_t,kN_+)$, respectively. In each weight there are two factors as in \eqref{eq:bundle-weights} on $Z$ and one on $T$. Summing over the $kq+1$ weights and taking leading terms gives \eqref{eq:vol2} and \eqref{eq:vol1}.

\emph{Step 2. The moving parts.}
Let $\lambda=1/(r-q)$ and $\delta=q/(r-q)<1$. Both tend to zero as $t,q/r\to0$. We write $\lambda M_\Sigma$ as a klt adjoint on either bundle. Let $K$ be the canonical divisor of the bundle, and let $D_i\sim\xi-\pi^*S_i$ be the zero divisor of the $i$-th fibre coordinate, where $(S_1,S_2)=(0,S)$ on the slice. Since $K+D_1+D_2\sim\pi^*K_\Sigma$ and $S_1+S_2=K_\Sigma$, we obtain
$$
 \lambda M_\Sigma-K-(1-\delta)(D_1+D_2)
 \sim_\Q 3\delta\xi+(1+\delta)t\pi^*A_\Sigma .
$$
Since $S_i$ is pseudo-effective and $A_\Sigma$ is big, there is
$$
 0\le E_i\sim_\Q 3\delta S_i+(1+\delta)tA_\Sigma .
$$
The degree of $E_i$ with respect to a fixed very ample divisor tends to zero with $t$ and $q/r$. This degree bounds the multiplicity at every point of the smooth base $\Sigma$, and therefore $(\Sigma,E_i)$ is klt.

For sufficiently divisible $k$, let $\Xi$ be $1/k$ times a general member of the pencil spanned by the two divisors
$$
 k\pi^*E_1+3k\delta D_1,\qquad k\pi^*E_2+3k\delta D_2 .
$$
Then $K+(1-\delta)(D_1+D_2)+\Xi\sim_\Q\lambda M_\Sigma$.

Off $D_i$, the $i$-th generator restricts to $k\pi^*E_i$, and local triviality shows that $(1-\delta)(D_1+D_2)+\pi^*E_i$ is klt. The two open sets cover the bundle. On a log resolution of the pencil and the two sections, the fixed part is bounded by the pullback of either generator. Since the moving part has coefficient $1/k<1$, Bertini gives a klt boundary $(1-\delta)(D_1+D_2)+\Xi$.

The adjoint is big by Step~1. By~\ref{mmp:klt}, we obtain a $\Q$-factorial good minimal model $(Z',\Delta)$. On a common resolution, with pullbacks understood, we have for sufficiently divisible $k$
$$
 |kM_\Sigma|=|kP|+F_k,\qquad P=(r-q)(K_{Z'}+\Delta),
$$
where $F_k$ is the fixed part. On $T$ the subsystem of weight $kq$ has coefficient space $H^0(X,kL)$ and moving part $kN_0$. Its fixed part contains $F_k$, hence $P-N_0$ is $\Q$-linearly equivalent to an effective divisor.
\end{proof}

\subsection{Moving branch divisors}
We use the positivity of $K_Y$ on curves in the second factor to find a branch divisor in the first.

\begin{lemma}\label{lem:branch}
Let $Y$ be a smooth projective variety of dimension $n\ge2$ such that $K_Y\cdot C>0$ for any integral curve $C$ through a very general point of $Y$. Let $p\colon\mathcal V\to B$ be a smooth projective morphism with integral fibres of dimension $n$, where $B$ is smooth. Suppose that
$$
 (f,g)\colon\mathcal V\longrightarrow Y\times Y
$$
is dominant and that both $f_t,g_t\colon\mathcal V_t\to Y$ are generically finite for general $t\in B$. Then the divisorial images of the ramification primes of $f_t$ cover a dense subset of $Y$ as $t$ varies in any dense open subset of $B$.
\end{lemma}
\begin{proof}
After restricting to any dense open in $B$, we can cut the base down to dimension $n$. At a general point the differential of $(f,g)$ is surjective, and injective on the tangent space to the fibre of $p$. Hence the family over a general $n$-dimensional slice through the base point still dominates $Y\times Y$.

Let $R_a$ and $R_b$ be the ramification divisors of the generically finite morphisms
$$
 a=(p,f)\colon\mathcal V\to B\times Y,\qquad b=(f,g)\colon\mathcal V\to Y\times Y .
$$
The canonical divisors of the two products have the first copy of $K_Y$ in common, hence
\begin{equation}\label{eq:two-ram}
 g^*K_Y-p^*K_B\sim R_a-R_b .
\end{equation}

Let $P$ be a component of $R_a$ dominating $B$ such that $\overline{a(P)}$ is a divisor. If $f(P)$ is not dense in $Y$, then $\overline{a(P)}=B\times J$ for a prime divisor $J$ on $Y$. Let $x$ and $u$ be local equations of $J$ and of $P$ at general points, so that $f^*x$ is $u^e$ times a unit, where $e=\ord_P f^*J$. Since $P$ maps generically finitely and separably to $B\times J$, the coefficient of $P$ in $R_a$ is $e-1$. The exterior product defining the Jacobian of $b$ has a factor $d(f^*x)$ divisible by $u^{e-1}$, and hence
$$
 \operatorname{coeff}_P R_a=e-1\le\operatorname{coeff}_P R_b .
$$

Suppose that no such $P$ dominates $Y$ by $f$. On a general fibre $\mathcal V_t$, the positive part of $R_a-R_b$ maps by $f_t$ into a set of codimension at least two. Let $w\in \mathcal V_t$ be a very general point outside both ramification divisors. We take a general complete intersection curve through $f_t(w)$ avoiding that set. Since $f_t$ is \'etale at $w$, the component $C$ of the inverse image through $w$ is a curve. Since $g_t$ is quasi-finite at $w$, $g_t(C)$ is a curve through a very general point of $Y$. By \eqref{eq:two-ram},
$$
 0<K_Y\cdot (g_t)_*C=(R_a-R_b)\cdot C\le0 ,
$$
a contradiction. Hence some component $P$ as above dominates $Y$ by $f$. Since $R_a|_{\mathcal V_t}=R_{f_t}$ for general $t$, the divisorial images of the components of $P\cap \mathcal V_t$ are dense in $Y$ as $t$ varies.
\end{proof}

\subsection{Fixing one point}

The following bigness criterion is used in the multisection case.

\begin{proposition}\label{q:signed}
Assume $\GMM_{n-1}$. Let $(W,S)$ be a projective log smooth pair of dimension $n$ with $S$ reduced. Suppose that $K_W$ is pseudo-effective, $\kappa(W)=-\infty$ and $K_W\sim_\Q G$ for a $\Q$-divisor $G$ supported on $S$. Then $K_W+S$ is big.
\end{proposition}

For log resolutions of scaling models, OpenAI deduced this result from abundance on a model with reduced boundary \cite[Theorem~3.1 and Proposition~6.10]{Ope26}.

\begin{proof}
Run a $(K_W+S)$-MMP with ample scaling as in~\ref{mmp:scaling}. In an infinite MMP only finitely many steps are divisorial. By special termination (\ref{mmp:special}), for $i\gg0$ the flipping curves are disjoint from the transform $S_i$ of $S$. The transform $G_i+S_i\sim_\Q K_{W_i}+S_i$ of $G+S$ is supported on $S_i$ and has degree zero on each such curve, a contradiction. Since $K_W+S$ is pseudo-effective, we end with a minimal model $(V,D)$, and the transform of $G+S$ has the form
$$
 K_V+D\sim_\Q P-N,\qquad P,N\ge0,
$$
where $P,N$ are supported on $D$ and have no common component.

Suppose $D\ne0$. By pushforward from a common resolution, $K_V$ is pseudo-effective. Intersecting $K_V+D$ with a general complete intersection curve shows that $P\ne0$. Since $K_V+\tfrac12D$ is pseudo-effective, Lemma~\ref{lem:boundary} yields an effective $M\sim_\Q K_V+D$ omitting a component of $P$. Hence $P$ and $M+N$ are distinct effective representatives of the same class, and $\kappa(V,P)>0$. By Lemma~\ref{lem:pencil} on a resolution and pushforward, $K_V+\epsilon P$ is big for every $\epsilon>0$. For small $\epsilon$ we have $D\ge\epsilon P$, and so $K_V+D$ is big. Birational invariance of the log pluricanonical sections under this MMP proves that $K_W+S$ is big.

If $D=0$, let $a\colon W'\to W$ and $b\colon W'\to V$ be a common resolution. The divisor $G'=a^*G$ is $b$-exceptional and pseudo-effective. Let $H$ be a very ample Cartier divisor on $V$ and let $s>0$ be rational. Since $b^*H$ is big, there is $0\le P_s\sim_\Q G'+sb^*H$. By negativity, $P_s-G'=b^*b_*P_s\ge0$. Since $P_s-G'\sim_\Q sb^*H$, its degree against a fixed very ample divisor on $W'$ tends to zero with $s$, and so does each coefficient. Thus $G'\ge0$, contrary to $\kappa(W)=-\infty$.
\end{proof}

Let $\pi\colon Z\to X\times X$ be the bundle and $T=\pi^{-1}(\{x\}\times X)$ its slice. On the models of Lemma~\ref{lem:bundle}, let $P_Z$ and $P_T$ be the semiample moving parts of $M$ and $M_T=M|_T$. We keep the notation for pullbacks of divisors and strict transforms of subvarieties. By \eqref{eq:weight-minima}, \eqref{eq:vol2} and \eqref{eq:vol1}, there are uniform constants $c_1,c_2>0$ such that
$$
 c_1q\le P_T^{n+1}\le c_2q,\qquad c_1q\le P_Z^{2n+1}\le c_2q .
$$

\begin{lemma}\label{lem:one-point-minimum}
Along any such sequence, $\varepsilon(P_T)\to\infty$.
\end{lemma}

\begin{proof}
Suppose that $\varepsilon(P_T)$ is bounded along a subsequence. Since $P_T^{n+1}\to\infty$, \eqref{eq:minima-volume} gives $\tau(P_T)\to\infty$. By Proposition~\ref{prop:minima-gap} we obtain a covering family whose very general member $V$ is not of general type, with $0<s=\dim V<n+1$ and $P_T^s\cdot V$ bounded. We consider the strict transform of $V$ on $T$.

Let $W_0$ be the image of $V$ on $X$, and suppose that $V$ contains the general bundle fibre over $W_0$. Since $L$ and $L+qS$ are big, the two end weights have sections in a common divisible degree. On a general fibre over $W_0$, their restrictions are nonzero multiples of the two coordinate powers, so the moving part has degree $q$ there. On a common resolution, \mbox{$P_T-N_0$} has an effective representative by Lemma~\ref{lem:bundle}. A general $V$ is not contained in the support of this representative. By nefness and the projection formula, we obtain
$$
 P_T^s\cdot V\ge P_TN_0^{s-1}\cdot V
 =q\,N_0^{s-1}\cdot W_0\ge q(c_0\epsilon)^{s-1}.
$$
Here $W_0$ is taken on $X_t$, and the last inequality follows from \eqref{eq:minima-seshadri-degree} and \eqref{eq:weight-minima}, since the images cover $X_t$. When $s=1$ the degree of $W_0$ is one. This contradicts the bounded degree of $V$.

If $V$ maps generically finitely to a proper positive-dimensional image, Theorem~\ref{thm:cover} gives general type for the image, hence for $V$. We may therefore assume that $V$ is a multisection of degree $e>0$, distinct from the two coordinate sections. By Proposition~\ref{prop:minima-gap}(ii) there is a member of $|P_T|_\Q$ of multiplicity at least $a$ along $V$, where $a\to\infty$. Adding back the fixed part and pushing forward to $T$, we obtain $F\in|M_T|_\Q$ with $\operatorname{mult}_V F\ge a$, since the models are isomorphic near $\eta_V$.

With the notation of Lemma~\ref{lem:multisection}, let $F'_0,F'_\infty$ be the two restrictions of $F'$, and keep the notation $D_0,D_\infty,F'_0,F'_\infty$ for their pushforwards to $X_t$. Since $\phi_t$ extracts no divisors, pushforward preserves linear equivalence. Hence $D_0-D_\infty\sim eK_{X_t}$ and
$$
 aD_0\le F'_0\sim_\Q N_0+(q-\alpha)K_{X_t},\qquad
 aD_\infty\le F'_\infty\sim_\Q N_0+\beta K_{X_t}.
$$
Since $0\le\beta\le q-\alpha\le q$ and $K_{X_t}N_0^{n-1}\le N_0^n/r$, we obtain
$$
 (D_0+D_\infty)N_0^{n-1}
 \le \frac{2(1+q/r)}{a}N_0^n\longrightarrow 0.
$$
Let $p\colon\widetilde X_t\to X_t$ be a log resolution of $D_0+D_\infty$, and let $B$ be the reduced sum of the strict transform of the support and the exceptional primes. The divisor $G=K_{\widetilde X_t/X_t}+p^*(D_0-D_\infty)/e\sim_\Q K_{\widetilde X_t}$ is supported on $B$. Since $K_{\widetilde X_t}$ is pseudo-effective and $\kappa(\widetilde X_t)=-\infty$, Proposition~\ref{q:signed} shows that $K_{\widetilde X_t}+B$ is big. On the other hand,
$$
 (K_{\widetilde X_t}+B)(p^*N_0)^{n-1}
 \le (K_{X_t}+D_0+D_\infty)N_0^{n-1}\longrightarrow0.
$$
Since $N_0^n\ge\epsilon^n$, this contradicts Lemma~\ref{lem:log-adjoint-degree}.
\end{proof}

\subsection{The two projections}

\begin{lemma}\label{lem:two-projection-slice}
Let $\mu\colon\widehat Z\to Z$ resolve both the map to the model of $P_Z$ and the first projection $Z\dashrightarrow X_t$. We denote the induced morphism by $p_1\colon\widehat Z\to X_t$. Then there is a dense open subset $U\subset X_t$ such that $|k(P_Z-p_1^*N_-)|$ is free on $p_1^{-1}U$ for all sufficiently divisible $k$. For general $x\in U$, let $T_x$ be the strict transform of the slice over $x$. On a common resolution of $T_x$ and the model of $P_T$ we have $P_Z|_{T_x}\sim_\Q P_T$.
\end{lemma}

\begin{proof}
Let $\pi_1=\pr_1\pi$. We fix a sufficiently divisible $k$ for the moving systems of $M$, $M_T$ and $L_-$, and for the sections $s_j$ in Lemma~\ref{lem:bundle}. On a dense open set $U$ of the common isomorphism locus of $X$ and $X_t$, we trivialise $kL_-$, $kB$ and $S$, and take all $s_j$ and one section of $kL_-$ to be nonzero there. Under the identification of $U$ on $X$ and $X_t$, the maps $\pi_1\mu$ and $p_1$ coincide over $U$. Hence $\mu^{-1}(\pi_1^{-1}U)=p_1^{-1}U$.

For each weight $j$, the products $s_j\tau u^jv^{kq-j}$ with $\tau\in H^0(X,kL+(kq-j)S)$ on the second factor are sections $\sigma$ of $k(M-\pi_1^*L_-)$. Their products with sections of $kL_-$ on the first factor span a subsystem $\mathcal L$ of $|kM|$. In each weight one first-factor coefficient is a unit over $U$ and $\tau$ varies freely. Thus restriction to each slice over $U$ surjects onto $H^0(T,kM_T)$. More precisely, writing $\mathfrak b$ for the base ideal, we have on $U\times T$ by \eqref{eq:bundle-weights}
$$
 \mathfrak b(\mathcal L)|_{U\times T}
 =\mathfrak b(|kM|)|_{U\times T}
 =\pr_T^{-1}\mathfrak b(|kM_T|)\cdot\cO_{U\times T}.
$$
On a common resolution of $T_x$ and the model of $P_T$, the fixed divisor of $|kM|$ therefore restricts to that of $|kM_T|$. Hence $P_Z|_{T_x}\sim_\Q P_T$.

Let $E$ and $G$ be the fixed divisors of $|k\mu^*M|$ and $|k\mu^*\pi_1^*L_-|$ on $\widehat Z$. By \eqref{eq:good-model}, $k\mu^*\pi_1^*L_-=kp_1^*N_-+G$, where $G$ vanishes over $U$. Every product of $\mu^*\sigma$ and a section of $k\mu^*\pi_1^*L_-$ vanishes along $E$, and the latter system is free after subtracting $G$, hence $\operatorname{div}(\mu^*\sigma)+G\ge E$. The sections obtained from $\mu^*\sigma$ by adding $G$ and subtracting $E$ belong to the system of
$$
 k\mu^*(M-\pi_1^*L_-)+G-E\sim k(P_Z-p_1^*N_-) .
$$
By equality of base ideals, the product subsystem is free over $U$ after subtracting $E$. Hence these sections have no common zero on $p_1^{-1}U$, and neither do their powers.
\end{proof}

\begin{proof}[Proof of Proposition~\ref{q:jets}]
Suppose $\varepsilon(P_Z)$ stays bounded along a subsequence. Since $P_Z^{2n+1}\to\infty$, \eqref{eq:minima-volume} gives $\tau(P_Z)\to\infty$. By Proposition~\ref{prop:minima-gap}, on a further subsequence we obtain a covering family whose very general member $V$ is not of general type and satisfies
$$
 0<s=\dim V<2n+1,\qquad P_Z^s\cdot V\le C
$$
for some $s$ and $C$ independent of the index.

Let $c_3=c_0\epsilon/2$. For large indices, \eqref{eq:weight-minima} gives $\varepsilon(N_-)\ge c_3$.

We use $\widehat Z$, $p_1$ and $U$ from Lemma~\ref{lem:two-projection-slice}, and $W_1=p_1(V)$ and $j=\dim W_1$. Suppose $j<s$. Let $V_x$ be the general fibre cycle over $x\in W_1$ and $F$ its component through a very general incidence point. Then $\dim F=s-j$. Since the incidence dominates $Z$, in a local product with $T$ we can take $x$ very general on $X_t$ and the slice coordinate very general on $T$. The point is in the common isomorphism open, so $F$ is on the component dominating $T$ and maps birationally to its image on the model of $P_T$.

Since $V$ intersects $p_1^{-1}U$, Lemma~\ref{lem:two-projection-slice} shows that the restriction of $P_Z-p_1^*N_-$ to $V$ is $\Q$-linearly equivalent to an effective divisor. By the nefness of $P_Z$ and $p_1^*N_-$ and the projection formula,
\begin{align*}
 C&\ge P_Z^s\cdot V\ge(p_1^*N_-)^jP_Z^{s-j}\cdot V\\
 &= (N_-^j\cdot W_1)(P_Z^{s-j}\cdot V_x)
 \ge (N_-^j\cdot W_1)(P_T^{s-j}\cdot F).
\end{align*}
The last inequality uses the slice restriction in Lemma~\ref{lem:two-projection-slice} and the nonnegative degrees of the other components. By \eqref{eq:minima-seshadri-degree}, the two factors are at least $c_3^j$ and $\varepsilon(P_T)^{s-j}$. For $j=0$ the first equals one. The second tends to infinity by Lemma~\ref{lem:one-point-minimum}. Hence $j=s$.

Interchanging the factors, both projections are generically finite onto their images. If $s<n$, then Theorem~\ref{thm:cover} makes a very general image of general type, and ramification makes $V$ of general type. Hence $s=n$, and both projections dominate $X$.

Let $Y\to X$ be the smooth model of Theorem~\ref{thm:gl-reduction}. As $\kappa(X)=-\infty$, we have $K_Y\cdot C>0$ for each integral curve $C$ through a very general point. After a generically finite base change, resolve the family of the $V$ and both projections to $Y$, then shrink to obtain a smooth projective family with general fibre $\widetilde V$. Since the $V$ cover $Z$, the joint map dominates $Y\times Y$. By Lemma~\ref{lem:branch}, after a finite extension of the parameter field there is a family of ramification primes $R$ of the first projection whose divisorial images cover a dense subset of $Y$.

We shrink $U$ so that $Y$, $X$ and $X_t$ are isomorphic over $U$. A very general point of the family of ramification divisors maps to a very general parameter and a very general point of $U$. Let $J$ be the strict transform on $X_t$ of the corresponding branch divisor. On a higher model of $\widetilde V$ mapping to $\widehat Z$, we take the strict transform of $R$. As $J\cap U\ne\varnothing$, Lemma~\ref{lem:two-projection-slice} shows that the restriction of $P_Z-p_1^*N_-$ to $R$ is $\Q$-linearly equivalent to an effective divisor. The ramification formula for the first projection $g\colon\widetilde V\to Y$ reads
$$
 K_{\widetilde V}-R=g^*K_Y+R_g-R ,
$$
where $R_g$ is the ramification divisor. Since $K_Y$ is pseudo-effective and $R_g\ge R$, the difference $K_{\widetilde V}-R$ is pseudo-effective. By \eqref{eq:minima-seshadri-degree}, nefness and the projection formula we obtain
$$
 0<c_3^{n-1}\le N_-^{n-1}\cdot J\le(p_1^*N_-)^{n-1}\cdot R
 \le P_Z^{n-1}\cdot R\le K_{\widetilde V}P_Z^{n-1},
$$
contradicting \eqref{eq:minima-gap-adjoint}.

Suppose Proposition~\ref{q:jets} failed for this $\epsilon$. Then there are $q_i\to\infty$ and rational $0<t_i<1/i$ violating the conclusion with $q_i/r_i<1/i$, where $r_i=\lceil\epsilon/\mu_{t_i}\rceil$. For large $i$, $\varepsilon(P_Z)>n+2$. By Definition~\ref{ses:jets} with $a=n+2$, in a sufficiently divisible degree $k$ the system on the ample model generates $(n+2)k$-jets at a very general point. The fixed factor is a unit there, so $|kM|$ generates these jets on a dense open of $Z$. By the multiplication argument after Definition~\ref{def:jets}, the same open set works for all multiples of $k$, a contradiction.
\end{proof}

\section{Ordinary jets along the diagonal: proof of Theorem~\ref{thm:ordinary}}\label{sec:ordinary}

The ranks of jet evaluation on the slices control the loss of vanishing in the two-point jet determinant. Exterior products of the slice jets compensate for this loss.

\subsection{Jet evaluation of vector bundle sections}

\begin{lemma}\label{lem:slice-jet-rank}
Let $E$ be a vector bundle of rank $e$ on a smooth integral complex
variety $W$ of dimension $n\ge1$ and let $U\subset H^0(W,E)$ be a finite-dimensional
subspace generating $E$ at the generic point. Let $0\le a\le l$ be integers and fix local coordinates and a
trivialisation of $E$ at $x\in W$.
We write $c_i=\binom{n+i-1}{n-1}$ and assign weight $w_i=n$ to a jet
evaluation row of order $i\le a$, and weight $w_i=c_a/c_i$ if $a<i\le l$.
There are $e$ sections in $U$ with nonzero wedge $D$ such that the total
weight of any independent set of these rows on $U$ is at most
$c_a(ne+\ord_xD)$.
\end{lemma}

\begin{proof}
Let $U_i$ consist of the sections vanishing to order at least $i$ at $x$
and let $\rho_i$ be their generic rank. On any fixed tangent vector the
degree $i$ initial forms span a subspace of the fibre of dimension at
most $\rho_i$. Indeed, the wedge of any $\rho_i+1$ sections of $U_i$ is
zero, and so is its term of degree $i(\rho_i+1)$. Since evaluation at
$c_i$ general tangent vectors determines a degree $i$ form,
$\dim U_i/U_{i+1}\le c_i\rho_i$.

We extend a basis of the row span degree by degree. This adds
$\dim U_i/U_{i+1}$ rows of degree $i$. The basis has maximal rank through
each degree and hence maximal total weight, since the weights are
nonincreasing. We extend a generic basis from $U_l$ through
$U_{l-1},\ldots,U_0$ and denote its wedge by $D$. If $t_p$ is the
vanishing order of the $p$-th section truncated at $l$, then
$\#\{p:t_p\ge i\}=\rho_i$ for $0\le i\le l$ and $\ord_xD\ge\sum_p t_p$.
For $t\le a$ we have $\sum_{i=0}^t w_ic_i=(n+t)c_t\le(n+t)c_a$,
and for $t>a$ the sum is $(n+t)c_a$. For the total weight we obtain
$$
 \sum_{i=0}^l w_i\dim(U_i/U_{i+1})\le\sum_{i=0}^l w_ic_i\rho_i=\sum_p\sum_{i=0}^{t_p}w_ic_i
 \le c_a(ne+\ord_xD).
$$
\end{proof}

\subsection{The jet determinant}

Under the assumptions of Theorem~\ref{thm:ordinary}, let $V=H^0(Z,kM)$, $R=\binom{2n+1+l}{2n+1}$, $N=kR$ and $B=2L+qS$. By \eqref{eq:bundle-weights}, there are $R$ weight vectors in $V$ whose $l$-jets form a basis at a general point. Let $j_1,\ldots,j_R$ be their weights. We denote their nonzero jet determinant by $\sigma$ and write $a=\ord_\Gamma\sigma$.

Using one extra variable, we homogenise the monomials of degree at most $l$ in $2n+1$ variables. By symmetry, the sum of the exponents of each variable is
$$
 C_l=\frac{l R}{2n+2}=\binom{2n+1+l}{2n+2}.
$$

\begin{lemma}\label{lem:jet-determinant-restrictions}
For a general point $x\in W$, there exists $A_x\in|NB+2C_lK_W|$ such that $\operatorname{mult}_x A_x\ge2a$.
\end{lemma}

\begin{proof}
On the open set $Z^\circ$ where $u,v$ are isomorphisms, we have $\cO_Z(1)|_{Z^\circ}\simeq\pi^*\cO(S_2)$ via $v$, and $w=v^{-1}u$ trivialises $\pi^*\cO(S_2-S_1)$. Changing the local trivialisations of $\cO_W(S)$ multiplies the fibre coordinate $w=u/v$ by a unit on the base. Hence the relative form $dw/w$ trivialises the relative canonical bundle. In local base coordinates $(z,y)$ we use the jet rows
$$
 \partial_z^\alpha\partial_y^\beta(w\partial_w)^s,\qquad
 |\alpha|+|\beta|+s\le l .
$$
These are ordinary derivatives in the local analytic coordinates $(z,y,\log w)$. Across the graded pieces $\cO_Z(kM)\otimes\operatorname{Sym}^i\Omega_Z^1$ of the jet filtration for $0\le i\le l$, each cotangent variable has total exponent $C_l$, so the canonical contribution on $Z^\circ$ is $C_l K_Z|_{Z^\circ}=\pi^*(C_l K_{W\times W})$.

Using $v$ in the local trivialisation, we write the section in column $i$ as $w^{j_i}F_i(z,y)$. Factoring out the powers of $w$ gives
$$
 \sigma=w^J\tau,\qquad J=\sum_i j_i,\qquad
 \tau=\det\bigl(j_i^s\partial_z^\alpha\partial_y^\beta F_i\bigr)_{\alpha,\beta,s;\,i},
$$
where $j_i^0=1$. The determinant line on $Z^\circ$ is the pullback of $N(L_1+L_2+qS_2)+C_l K_{W\times W}$. Dividing by $w^J$ subtracts $J(S_2-S_1)$ from this divisor on the base. Since the quotient does not depend on $w$, we obtain
$$
 0\ne\tau\in H^0\!\left(W\times W,\cO_W(NL+JS+C_l K_W)
                  \boxtimes\cO_W(NL+(Nq-J)S+C_l K_W)\right).
$$

For general $x$ the two restrictions $\tau(x,-)$ and $\tau(-,x)$ are nonzero. In common local trivialisations they are restrictions of $\sigma$ with $w=1$, so each vanishes at $x$ to order at least $a$. After trivialising the constant fibres, the zero divisor $A_x$ of their product has class $NB+2C_lK_W$ and multiplicity at least $2a$ at $x$.
\end{proof}

\begin{lemma}\label{lem:jet-determinant-slices}
For a general point $x\in W$, there exists $T_x\in|NB+C_lK_W|$ such that $\operatorname{mult}_x T_x\ge(n+1)C_l-na$.
\end{lemma}

\begin{proof}
Let $p=\pr_1\pi$, and let $I$ be the ideal sheaf of the identity section $\gamma\colon W\to Z$, whose image is $\Gamma$. In common local trivialisations, $\gamma(x)=(x,x,1)$ for the coordinate $w=u/v$. For $0\le b\le l$ we set
$$
 E_b=p_*(\cO_Z(kM)\otimes\cO_Z/I^{b+1}),\qquad
 e_b=\rk E_b=\binom{n+1+b}{n+1}.
$$
Near $\Gamma$ we use coordinates $(z,t)$, with $z$ on the first factor and $t=(y-z,\log w)$ on the slice, where $y$ is the coordinate on the second factor. We trivialise $\cO_W(S)$ in the same way on both factors. Then $I=(t)$, and $E_b$ is locally free with fibre the Taylor coefficients through degree $b$ in $t$. By \eqref{eq:bundle-diagonal}, the graded pieces are $\cO_W(kB)\otimes\operatorname{Sym}^i\cE$ for $0\le i\le b$, where $\cE=I/I^2$. The conormal sequence of $\Gamma\subset W\times\PP^1=\pi^{-1}\Delta\subset Z$ is
$$
 0\longrightarrow\Omega_W^1\longrightarrow\cE\longrightarrow\cO_W\longrightarrow0 .
$$
Each variable contributes total exponent $\binom{n+1+b}{n+2}$ among monomials of degree at most $b$. Hence
$$
 \det E_b\simeq\cO_W\bigl(ke_b B+\tbinom{n+1+b}{n+2}K_W\bigr).
$$

The image $U_b$ of $V$ in $H^0(W,E_b)$ generates $E_b$ at a general point.
Indeed, on a common dense open of the first factor every nonzero first weight space $H^0(W,kL+jS)$ evaluates nontrivially. Trivialising $kL$ and $S$ there makes the system on the slice independent of the first point, with weight $j$ equal to $H^0(W,kL+(kq-j)S)w^j$ when the first weight space is nonzero and zero otherwise. Restricted from $Z$, the sum of these weight spaces generates $l$-jets at a general point of the slice. Invariance under $w\mapsto cw$ for $c\ne0$ gives generation at $w=1$ over a general second point. Taking the first point equal to that point proves the claim for every $b$.

For general $x\in W$ the initial form of $\sigma$ along $\Gamma$ is nonzero at $\gamma(x)$. We take a general direction in the slice as the $t_1$-axis. In the adapted coordinates $(z,t)$ the determinant of the ordinary derivative rows represents $\sigma$ up to a unit. On this axis let $v_r(t_1)=\sum_{\nu\ge0}v_{r,\nu}t_1^\nu$ be the row indexed by $(\alpha_r,\beta_r)$. By multilinearity,
$$
 0\ne [t_1^a]\det\bigl(v_r(t_1)\bigr)_{r=1}^R
 =\sum_{\nu_1+\cdots+\nu_R=a}\det\bigl(v_{r,\nu_r}\bigr)_{r=1}^R .
$$
We fix one nonzero summand for all $b$. The row $v_{r,\nu_r}$ is the derivative row $(\alpha_r,\beta_r+\nu_r\varepsilon_1)$ divided by $\nu_r!$, where $\varepsilon_1$ is the first coordinate multi-index.

For $0\le b\le l$ let $d_b=\#\{r:|\beta_r|\le b<|\beta_r|+\nu_r\}$. Each row is counted at most $\nu_r$ times, so $\sum_b d_b\le\sum_r\nu_r=a$. The shifted rows of slice degree at most $b$ are independent on the $R$ columns. They factor through $V\to U_b$ since the Taylor coefficients in $t$ through degree $b$ are the local components of a section of $E_b$. The base degree stays at most $l$. With the weights of Lemma~\ref{lem:slice-jet-rank} for $h=l-b$, the original rows of slice degree at most $b$ have total weight
$$
 ne_b\sum_{i=0}^h c_i+c_h\sum_{i=h+1}^l e_{l-i}
 =c_h\bigl((n+h)e_b+f_b\bigr).
$$
Here $f_b=\sum_{j=0}^{b-1}e_j=\binom{n+1+b}{n+2}$ is the coefficient of $K_W$ in the formula for $\det E_b$. Each lost row has weight at most $n$. By the lemma, there is a nonzero wedge $D_{b,x}$ of sections of $U_b$ with
$$
 c_h\ord_xD_{b,x}\ge c_h(he_b+f_b)-nd_b.
$$

Grouping monomials of total degree at most $l$ by base degree $h$ gives
$$
 \sum_{h+b=l}c_h e_b=R,\qquad
 \sum_{h+b=l}h c_h e_b=nC_l,\qquad
 \sum_{h+b=l}c_h f_b=C_l.
$$
The last two sums count the exponents in the base variables and in one slice variable, respectively. The product $\prod_{b=0}^l D_{b,x}^{c_{l-b}}$ is a nonzero section of $\cO_W(NB+C_lK_W)$. For its zero divisor $T_x$, summing over $b$ gives $\operatorname{mult}_x T_x\ge(n+1)C_l-n\sum_b d_b\ge(n+1)C_l-na$.
\end{proof}

\begin{proof}[Proof of Theorem~\ref{thm:ordinary}]
For general $x$, Lemmas~\ref{lem:jet-determinant-restrictions} and~\ref{lem:jet-determinant-slices} give an effective divisor
$$
 nA_x+2T_x\in|N(n+2)B+2(n+1)C_lK_W|,
 \qquad
 \operatorname{mult}_x(nA_x+2T_x)\ge 2(n+1)C_l=lR .
$$
For this fixed line bundle, the existence of a nonzero section vanishing to order at least $lR$ is a closed condition in $x$, so it holds at every point. Dividing the divisor of such a section by $N(n+2)$ proves \eqref{eq:highorder}, since $lR/(N(n+2))=l/((n+2)k)$.
\end{proof}

\begin{example}[Sharpness of Theorem~\ref{thm:ordinary}]\label{ex:sharpness}
Let $W=\PP^n$, $S=H$ a hyperplane, $L=0$, $q=l$ and $k=1$. The map given by $|\xi|$ is an isomorphism over the open subset of $\PP^{2n+1}$ where both coordinate blocks are nonzero. The blocks determine the two base points, and their relative scale determines the quotient. Hence $|l\xi|$ generates $l$-jets there. The class in Theorem~\ref{thm:ordinary} is $\frac{l}{n+2}H$. A general line through $x$ bounds the multiplicity by $\frac{l}{n+2}$, which a hyperplane through $x$ with that coefficient attains.
\end{example}

\section{From nonvanishing to good minimal models}\label{sec:good}

\begin{proof}[Proof of $\GMM$]
We induct on $n=\dim X$, starting with the immediate case $n=0$. For $n=1$, a smooth projective curve with pseudo-effective canonical divisor has genus at least one, so $\NV_1$ holds. For $n\ge2$, Sections~\ref{sec:cover}--\ref{sec:ordinary} prove $\NV_n$ under $\GMM_{n-1}$.

We first prove $\GMM$ in dimension $n$ over a point. By Theorem~\ref{thm:reduce-lc}, we can assume $(X,B)$ is log smooth with $B$ a $\Q$-boundary, $\lfloor B\rfloor=0$ and $K_X$ pseudo-effective. By $\NV_n$ there is an effective $F\sim_\Q K_X$. For $E=F+B$ we have
$$
 K_X+B\sim_\Q E,\qquad E\ge B .
$$
If $E=0$, then $K_X+B\sim_\Q0$. If $\kappa(X,E)\ge1$, then Theorem~\ref{thm:positive-kappa} yields a good minimal model.

Suppose $E\ne0$ and $\kappa(X,E)=0$. Following \cite[proof of Theorem~7.1]{DHP13}, let $p\colon W\to X$ be a log resolution of $(X,E_{\rm red})$, and let $S$ be the union, with reduced structure, of the strict transform of $E_{\rm red}$ and all $p$-exceptional primes. Then
$$
 K_W+S\sim_\Q G:=p^*E+K_W+S-p^*(K_X+B).
$$
For each component $T$ of $E_{\rm red}$, the coefficient of $G-p^*E$ along its strict transform is $1-\operatorname{coeff}_T B$. Along a $p$-exceptional prime the coefficient is the log discrepancy of $(X,B)$. Both are positive, hence $G\ge0$ and $\operatorname{Supp}G=S$. Since $p_*G=E+E_{\rm red}-B\le cE$ for some integer $c>0$, pushforward embeds $H^0(W,mG)$ in $H^0(X,mcE)$ in divisible degrees, and so $\kappa(W,G)=0$.

Run a $(K_W+S)$-MMP with ample scaling as in~\ref{mmp:scaling}. For each curve $C$ contracted at step $i$, the transform $G_i$ of $G$ satisfies $G_i\ge0$ and $G_i\cdot C<0$, so $C\subset\operatorname{Supp}G_i=S_i$. Thus every contracted prime is a component of $S$, and special termination (\ref{mmp:special}) rules out an infinite sequence of flips. Since $G\ge0$, the MMP ends with a minimal model $(V,S_V)$.

On $V$ we have $K_V+S_V\sim_\Q G_V\ge0$ and $\operatorname{Supp}G_V=S_V$. The MMP preserves log pluricanonical sections. Since $\kappa(W,G)=0$, the only member of $|m(K_V+S_V)|$ is $mG_V$ in sufficiently divisible degrees. If $S_V\ne0$, then
$$
 K_V+(1-\delta)S_V\sim_\Q G_V-\delta S_V\ge0
$$
for small rational $\delta>0$. By Lemma~\ref{lem:boundary}, there is a member omitting a component of $S_V$, a contradiction. Hence $S_V=G_V=0$ and $K_V\sim_\Q0$.

In particular, $W\dashrightarrow V$ contracts all $p$-exceptional primes, so $X\dashrightarrow V$ extracts no divisor, and its contracted primes on $X$ are precisely the components of $E_{\rm red}$. For compatible canonical divisors, the $\Q$-principal divisor $K_X+B-E$ pushes forward to $K_V$. On a common resolution $a\colon Z\to X$, $b\colon Z\to V$, we have
$$
 a^*(K_X+B)=b^*K_V+a^*E .
$$
The effective $b$-exceptional divisor $a^*E$ has positive coefficient along the strict transform of each contracted prime on $X$. Hence $(V,0)$ is a good minimal model of $(X,B)$.

Suppose now that the image of $X$ has positive dimension. Let $F$ be a very general fibre of the Stein factorisation over the image. By adjunction $(F,B|_F)$ is lc. Restricting a sequence of effective divisors whose relative classes tend to $[K_X+B]$ shows that $K_F+B|_F=(K_X+B)|_F$ is pseudo-effective. Since $\dim F\le n-1$, $\GMM_{n-1}$ gives abundance on $F$, hence over the Stein base \cite[Lemma~2.10]{HH20}. Each lc centre has relative dimension at most $n-1$. In these dimensions $\GMM_{n-1}$ and \cite[Corollary~1.3.3]{BCHM10} give good minimal models or Mori fibre spaces for projective klt pairs. Since pseudo-effectivity excludes a Mori fibre space, \cite[Theorems~1.2 and~1.7]{HH20} give, respectively, a good minimal model allowing extraction and a relative MMP ending in a nef model that extracts no divisors. By the negativity lemma the two adjoints have equal pullbacks on a common resolution, so the latter model is also good. The Stein base is finite over the image, so this is a good minimal model over $Z$.

Finally, if $K_X+B$ is nef over $Z$, the negativity lemma shows that its pullback agrees with the pullback of the adjoint on a good minimal model. Relative semiampleness descends from the common resolution.
\end{proof}

\makeatletter
\begingroup
\let\@tocwrite\@gobbletwo
\makeatother
\section*{Acknowledgments}

The first named author is supported by Overseas High-Level Young Talent Recruitment
Programs and is partially supported by the Chongqing Natural Science Foundation Innovation
and Development Joint Fund CSTB2023NSCQ-LZX0031. The third named author is partially
supported by the National Key Research and Development Program of China (Grant No.
2024YFA1013201), the Natural Science Foundation of Chongqing (Grant No.
CSTB2024NSCQ-LZX0040), and the Special Project of Chongqing Municipal Science and Technology
Bureau (Grant No.\ 2025CCZ015).

\endgroup

\begin{thebibliography}{HMX18}
\bibitem[Bir12]{Bir12} C. Birkar, \emph{Existence of log canonical flips and a special LMMP}, Publ. Math. Inst. Hautes \'Etudes Sci. \textbf{115} (2012), \href{https://doi.org/10.1007/s10240-012-0039-5}{325--368}.

\bibitem[BCHM10]{BCHM10} C. Birkar, P. Cascini, C. D. Hacon and J. McKernan, \emph{Existence of minimal models for varieties of log general type}, J. Amer. Math. Soc. \textbf{23} (2010), \href{https://doi.org/10.1090/S0894-0347-09-00649-3}{405--468}.

\bibitem[BDPP13]{BDPP13} S. Boucksom, J.-P. Demailly, M. P\u{a}un and T. Peternell, \emph{The pseudo-effective cone of a compact K\"ahler manifold and varieties of negative Kodaira dimension}, J. Algebraic Geom. \textbf{22} (2013), \href{https://doi.org/10.1090/S1056-3911-2012-00574-8}{201--248}.

\bibitem[CP26a]{CP26a} J. Cao and M. P\u{a}un, \emph{Human variations on AI mathematics}, \href{https://arxiv.org/abs/2611.03225}{arXiv:2611.03225} (2026).

\bibitem[CP26b]{CP26b} J. Cao and M. P\u{a}un, \emph{Jet estimates and canonical non-vanishing---a survey}, \href{https://arxiv.org/abs/2612.21064}{arXiv:2612.21064} (2026).

\bibitem[DHP13]{DHP13} J.-P. Demailly, C. D. Hacon and M. P\u{a}un, \emph{Extension theorems, non-vanishing and the existence of good minimal models}, Acta Math. \textbf{210} (2013), \href{https://doi.org/10.1007/s11511-013-0094-x}{203--259}.

\bibitem[EKL95]{EKL95} L. Ein, O. K\"uchle and R. Lazarsfeld, \emph{Local positivity of ample line bundles}, J. Differential Geom. \textbf{42} (1995), \href{https://doi.org/10.4310/jdg/1214457231}{193--219}.

\bibitem[FG14]{FG14} Osamu Fujino and Yoshinori Gongyo, \emph{Log pluricanonical representations and the abundance conjecture}, Compos. Math. \textbf{150} (2014), \href{https://doi.org/10.1112/S0010437X13007495}{593--620}.

\bibitem[FH23]{FH23} Osamu Fujino and Kenta Hashizume, \emph{Adjunction and inversion of adjunction}, Nagoya Math. J. \textbf{249} (2023), \href{https://doi.org/10.1017/nmj.2022.24}{119--147}.

\bibitem[GL13]{GL13} Yoshinori Gongyo and B. Lehmann, \emph{Reduction maps and minimal model theory}, Compos. Math. \textbf{149} (2013), \href{https://doi.org/10.1112/S0010437X12000553}{295--308}. \href{https://arxiv.org/abs/1103.1605v2}{arXiv:1103.1605v2}.

\bibitem[HMX18]{HMX18} C. D. Hacon, J. McKernan and C. Xu, \emph{Boundedness of varieties of log general type}, Proc. Sympos. Pure Math. \textbf{97.1} (2018), \href{https://doi.org/10.1090/pspum/097.1/01677}{309--348}.

\bibitem[HH20]{HH20} Kenta Hashizume and Zhengyu Hu, \emph{On minimal model theory for log abundant lc pairs}, J. Reine Angew. Math. \textbf{767} (2020), \href{https://doi.org/10.1515/crelle-2019-0032}{109--159}.

\bibitem[KM98]{KM98} J. Koll\'ar and S. Mori, \emph{Birational geometry of algebraic varieties}, Cambridge Tracts in Mathematics \textbf{134}, Cambridge University Press, 1998. \href{https://doi.org/10.1017/CBO9780511662560}{doi:10.1017/CBO9780511662560}.

\bibitem[Laz04]{Laz04} R. Lazarsfeld, \emph{Positivity in algebraic geometry I}, Ergeb. Math. Grenzgeb. (3) \textbf{48}, Springer, Berlin, 2004. \href{https://doi.org/10.1007/978-3-642-18808-4}{doi:10.1007/978-3-642-18808-4}.

\bibitem[LM21]{LM21} V. Lazi\'c and F. Meng, \emph{On nonvanishing for uniruled log canonical pairs}, Electron. Res. Arch. \textbf{29} (2021), \href{https://doi.org/10.3934/era.2021039}{3297--3308}.

\bibitem[LP18]{LP18} V. Lazi\'c and T. Peternell, \emph{Abundance for varieties with many differential forms}, \'Epijournal G\'eom. Alg\'ebrique \textbf{2} (2018), \href{https://doi.org/10.46298/epiga.2018.volume2.3867}{article 1}.

\bibitem[Leh13]{Leh13} B. Lehmann, \emph{Comparing numerical dimensions}, Algebra Number Theory \textbf{7} (2013), \href{https://doi.org/10.2140/ant.2013.7.1065}{1065--1100}.

\bibitem[Ope26]{Ope26} OpenAI, \emph{Log abundance in characteristic zero}, \href{https://github.com/openai/math/blob/main/preprints/Log-abundance-in-characteristic-zero-September-24-2026/paper.pdf}{preprint}, 24 September 2026.

\end{thebibliography}
\end{document}